\documentclass[11pt,a4paper]{article}
\usepackage[utf8]{inputenc}
\usepackage[T1]{fontenc}
\usepackage{lmodern}
\usepackage{amsmath,amssymb,amsthm}
\usepackage[a4paper,margin=28mm]{geometry}
\usepackage{graphicx}
\usepackage{booktabs}
\usepackage{xcolor}
\PassOptionsToPackage{hyphens}{url}
\usepackage[hidelinks]{hyperref}

\theoremstyle{plain}
\newtheorem{theorem}{Theorem}[section]
\newtheorem{lemma}[theorem]{Lemma}
\newtheorem{proposition}[theorem]{Proposition}
\theoremstyle{definition}
\newtheorem{definition}[theorem]{Definition}
\newtheorem*{condT}{Condition (T)}
\newtheorem*{condK}{Condition (K)}
\theoremstyle{remark}
\newtheorem{remark}[theorem]{Remark}

\newcommand{\sgn}{\operatorname{sgn}}
\newcommand{\rot}{\operatorname{rot}}
\newcommand{\FF}{\mathbb{F}_2}

\title{Conway's thrackle conjecture:\\ an upper bound of $5n/4$}
\author{Ivan Filkovi\'c\\{\small\href{https://trivial.si}{trivial.si}}}
\date{1 December 2026}

\begin{document}
\maketitle

\begin{abstract}
A thrackle is a drawing of a graph in the plane in which every two edges meet exactly once,
either at a common endpoint or at a proper crossing. Conway conjectured that a thrackleable
graph has at most as many edges as vertices. We prove, with computer assistance, that this
holds for all graphs with at most $16$ vertices, extending the previous threshold of $12$. From
the Jordan curve theorem we derive two purely local necessary conditions on the crossing
pattern of a thrackle and encode them as Boolean formulas; for $244$ minimal graphs ($488$
rotation-system cases), a satisfiability solver refutes every formula. For all $384$ cases up
to $15$ vertices, archived DRAT (\texttt{.drup}) certificates are rewritten to LRAT by
\texttt{drat-trim} and checked by Lean's standard-library checker against formulas generated
directly by a Lean encoder; for the $104$ cases at $16$ vertices, where proofs reach
$18.4$~GiB, the solver streams LRAT proofs directly into a streaming Lean checker built on the
same verified primitives. Soundness of the encoder and of both checkers is proved in Lean's
kernel, with checking executed as compiled code; the classical mod-$2$ parity lemmas of
Lov\'asz, Pach and Szegedy independently exclude $250$ of the $488$ cases ($50$ of the $104$ at
$16$ vertices) without computation. A face-only discharging argument then yields
$m\le\lfloor\frac{5}{4}(n-1)\rfloor$ for every thrackleable graph with $n\ge5$ vertices and
$m$ edges (and $m\le\lfloor\frac{5}{4}(n-2)\rfloor$ if bipartite with $n\ge10$), improving the
previous best constant $4/3$ from $2026$. Finally, we prove analytically that the constant
$5/4$ is best possible from the $16$-vertex threshold and surface-embedding properties alone,
via a stretched all-decagon hexagonal lattice.
\end{abstract}

\section{Introduction}

A \emph{drawing} of a finite simple graph represents the vertices by distinct points of the
plane and the edges by simple arcs that join their ends and pass through no other vertex. Two
arcs \emph{cross} at a shared interior point if, in a small neighbourhood of that point, one
arc passes from one side of the other to the other side (as in \cite{LPS97}); touching is not
allowed. A drawing is a \emph{thrackle} if any two edges have exactly one point in common: a
common end, or a point at which they cross (Figure~\ref{fig:thrackle}). A graph with
such a drawing is \emph{thrackleable}. Conway conjectured in the 1960s that a thrackleable
graph has at most as many edges as vertices; see \cite{Woodall71}.

Throughout, $n$ and $m$ denote the numbers of vertices and edges of a graph. Lov\'asz, Pach
and Szegedy \cite{LPS97} proved $m\le 2n-3$ (for $n\ge2$) for thrackleable graphs, and Cairns
and Nikolayevsky \cite{CN00} proved $m\le\frac32(n-1)$. A series of papers, several of them
computer-assisted, lowered the constant $c$ in bounds of the form $m\le cn$ or $m\le c(n-1)$:
to $\frac{167}{117}<1.428$ in \cite{FP11} and, in further steps \cite{GX17,FP19,Xu21}, to
$\frac{18}{13}<1.385$ in \cite{Toth26,Scoppetto26}; see \cite{Simon26} for the history. In
October 2026 Simon \cite{Simon26} and, independently on the same day, Tomar \cite{Tomar26}
announced $m\le\lfloor\frac43(n-1)\rfloor$ for $n\ge4$. Simon's argument uses Conway's
conjecture for graphs with at most $12$ vertices, which Pammer \cite[Observation~5.16]{Pammer14}
verified by computer and which Simon verified again; he also shows that his argument cannot
give a constant below $\frac43$ from this input. Tomar avoids \cite{Pammer14} by excluding
$23$ targeted graphs on at most $12$ vertices (notably $\mathrm{DB}(6,8,-1)$ and
$\mathrm{DB}(6,10,-3)$) via Fulek--Pach planarity backtracking, with both the discharging
deduction (from five axiomatised thrackle properties) and the $K_5$/$K_{3,3}$ minor
certificates of the search checked in Lean~4.

\begin{theorem}[computer-assisted]\label{thm:P16}
A graph with at most $16$ vertices and more edges than vertices is not thrackleable.
\end{theorem}

\begin{theorem}[computer-assisted]\label{thm:bound}
Every thrackleable graph with $n\ge5$ vertices and $m$ edges satisfies
\[
  m\;\le\;\Bigl\lfloor\frac{5(n-1)}{4}\Bigr\rfloor ,
\]
and if the graph is bipartite with $n\ge10$, then $m\le\lfloor\frac{5(n-2)}{4}\rfloor$.
\end{theorem}

Theorem~\ref{thm:bound} depends on the computation only through Theorem~\ref{thm:P16}, from
which it follows by a short face-only discharging argument (Section~\ref{sec:bound}). For
$n\le16$, Theorem~\ref{thm:P16} gives the stronger bound $m\le n$, so Theorem~\ref{thm:bound}
is of interest for $n\ge17$; its leading constant is $\frac{5}{4}=1.25$ (for $n=100$, at most
$123$ edges, or $122$ if bipartite, against $132$ from $\frac43$; for $n=1000$, at most $1248$
against $1332$). In contrast to the intermediate $15$-vertex threshold---which can be shown to
yield $m\le\lfloor(19n-20)/15\rfloor$ ($\frac{19}{15}\approx1.2667$, leaving a small gap above
a $43/34\approx1.2647$ plane-graph construction; Remark~\ref{rem:n15})---the constant $\frac54$
is \emph{exact} for the $16$-vertex threshold: no argument using only Theorem~\ref{thm:P16} and
the cellular-embedding properties of Lemma~\ref{lem:faces} can improve the asymptotic constant
below $\frac54$ (Proposition~\ref{prop:sharp}).

The proof of Theorem~\ref{thm:P16} has a mathematical part and a computational part. A
thrackle determines a \emph{crossing pattern}: which way any two edges cross, in which order
an edge meets the others, and the cyclic order of the edges at each vertex. In
Section~\ref{sec:conditions} we prove that every crossing pattern satisfies two conditions,
\textup{(T)} and \textup{(K)}, which express the Jordan curve theorem for certain closed
curves made of pieces of edges (Proposition~\ref{prop:necessity}). A graph with at most $16$
vertices and more edges than vertices contains a cycle of length $4$, which is not
thrackleable, or one of $244$ specific graphs (Lemma~\ref{lem:shapes}). For each of these
graphs and each of two rotation systems, which suffice by symmetry
(Lemma~\ref{lem:rotations}), a satisfiability solver shows that the formulas written for
\textup{(T)} and \textup{(K)} have no solution, and a formal proof shows that every
\emph{abstract pattern} that satisfies \textup{(T)} and \textup{(K)} would give a solution. So
there is no such pattern (Proposition~\ref{prop:unsat}); an abstract pattern is a choice of
the combinatorial data, whether or not it comes from a drawing. In addition, the mod-$2$
crossing-parity lemmas of Lov\'asz, Pach and Szegedy \cite[Lemmas~2.1(ii), 2.2 and~2.3]{LPS97}
(recast in our notation in Lemma~\ref{lem:parity-all}) independently exclude $250$ of the $488$
rotation-system cases ($50$ of the $104$ at $16$ vertices) without computation.

Conceptually, this approach sits at the junction of topological graph theory and certified
SAT solving. Generalised thrackles are governed by modulo-$2$ crossing parity, in the spirit
of the Hanani--Tutte theorem \cite{Tutte70,Schaefer13}; here we pair a modulo-$2$ separation
condition~\textup{(T)} with an integer-valued signed crossing condition~\textup{(K2)} (and
Remark~\ref{rem:K} illustrates that \textup{(T)} alone already fails on the $5$-vertex
figure-eight). While deciding realisability of general abstract topological graphs is
$\mathsf{NP}$-hard \cite{Kratochvil91} and existing SAT frameworks for simple drawings target
complete graphs via rotation systems and Kyn\v{c}l's local characterisation
\cite{Kyncl20,BergoldEtAl23,BergoldScheucher25}, for sparse thrackles the rotation system does
not determine crossing orders or signs; encoding the necessary local conditions \textup{(T)}
and \textup{(K)} directly bypasses realisability and refutes all $81$ minimal cases up to
$12$ vertices in about $1.3$ core-hours (versus over $100$ thread-days for just two
$12$-vertex graphs under planarity backtracking \cite{Tomar26}).

The words ``computer-assisted'' need a precise meaning here. Neither the SAT solver nor
\texttt{drat-trim} nor the Python formula writer has to be trusted. In the proof assistant
Lean~4 \cite{Lean4} (using only its three standard axioms \nolinkurl{propext},
\nolinkurl{Classical.choice} and \nolinkurl{Quot.sound}), we prove statement~\textup{(E)}
(\nolinkurl{formula_sat}): for every graph and rotation system, every abstract pattern that
satisfies the formalised conditions \textup{(T)} and \textup{(K)} extends to a solution of the
formula built by our Lean function \nolinkurl{formulaOf}, together with
\nolinkurl{formulaOf_noZero} (every literal emitted by \nolinkurl{formulaOf} is nonzero).
Combining these with the kernel-proved soundness of Lean's standard-library LRAT checker yields
two kernel-checked theorems with no side condition on the formula:
\begin{itemize}
\item \nolinkurl{no_pattern_of_lrat} for whole proof files, applied to compiled
  \texttt{formula check} runs on all $384$ archived DRAT (\texttt{.drup}) certificates for
  $5\le n\le15$ (after \texttt{drat-trim} rewriting to LRAT);
\item \nolinkurl{no_pattern_of_steps} for step-by-step streaming checks
  (\nolinkurl{Stream.lean}, $121$ lines), applied to compiled \texttt{streamcheck} runs on
  all $104$ cases at $n=16$ directly as the solver emits LRAT steps, reducing peak memory from
  $\sim31$~GiB at $n=15$ to at most $2.2$~GiB at $n=16$.
\end{itemize}
What has to be trusted is therefore: the paper-only mathematics of Sections~\ref{sec:conditions}
and~\ref{sec:check} (specifically Proposition~\ref{prop:necessity} and Lemmas~\ref{lem:shapes}
and~\ref{lem:rotations}); the formal statement of \textup{(T)}, \textup{(K)} and of the $488$
cases ($\approx325$ lines, plus \nolinkurl{Edges.lean}, \nolinkurl{Stream.lean}, the theorem
statements, and the brief case-lookup and verdict-reporting glue in \nolinkurl{Main.lean} and
\nolinkurl{StreamCheck.lean}) together with the well-formedness of those graph definitions; and
Lean's kernel together with Lean's compiler, C toolchain, execution environment and
verification logs across all $488$ cases. Section~\ref{sec:trust} gives full details, including
the exact verification differences between the archived $n\le15$ certificates and the streamed
$n=16$ run (whose $524$~GiB of raw proofs were not stored on disk, only their SHA-256 digests). The computation
covers all graphs with at most $16$ vertices, so \cite{Pammer14} is not used.

\section{Two conditions on the crossing pattern}\label{sec:conditions}

Before giving the formal definitions, we indicate the geometric picture behind our two
conditions. A thrackle determines a \emph{crossing pattern}: the sign of every crossing, the
linear order of crossings along each edge, and the cyclic rotation at each vertex. Condition
\textup{(T)} expresses the $\FF$-valued Jordan separation property for every triangle formed by
two adjacent edges and a third independent edge: the complementary regions admit a
$2$-colouring whose changes along every other edge are counted by its crossings with the
triangle. Condition \textup{(K)} cuts the sphere open along a single edge $r$ to leave a closed
disc $D$ whose boundary records the crossings along $r$ and the rotations at its ends;
\textup{(K1)} requires the half-edges leaving any other vertex to reach $\partial D$ in cyclic
rotation order, and \textup{(K2)} equates the integer-valued algebraic intersection number of
two two-leg chords in $D$ to the separation of their endpoints on $\partial D$. Crucially, both
conditions are purely local: every individual constraint of our encoding (for \textup{(K1)},
\textup{(K2)} and the tail-referenced equations of \textup{(T)}) involves at most five edges
(while a crossing-to-crossing equation of \textup{(T)} is the modulo-$2$ sum of two
tail-referenced ones and involves at most six edges), which allows them to be encoded as compact
Boolean formulas without global planarity tests.

\subsection{Drawings and patterns}\label{sec:drawings}

All graphs are finite and simple. Two different edges are \emph{adjacent} if they have a
common end and \emph{independent} otherwise; $I(e)$ denotes the set of edges independent of
the edge $e$. We fix a direction of every edge $e$, from its \emph{tail} $t(e)$ to its
\emph{head} $h(e)$. The choice is arbitrary; Lemma~\ref{lem:symmetry} says how it enters. We
draw on the sphere $S^2$ with a fixed orientation, so that the left and the right of a
directed arc, and clockwise and counterclockwise around a point, are defined; a drawing in
the plane is a drawing on the sphere that misses a point.

In this paper the edges of a drawing are polygonal arcs in the plane, identified with
$S^2\setminus\{\infty\}$ for a fixed point $\infty\in S^2$ off the drawing. This is no
restriction: in a thrackle with arbitrary simple arcs, any two edges have at most one common
point, so the vertices, the crossings and the pieces of the edges between them form a simple
topological plane graph; augmenting it inside faces with auxiliary arcs to a $2$-connected
triangulation (if needed), applying a piecewise-linear embedding together with the
Jordan--Sch\"onflies extension \cite[Sections~2.1--2.2]{MT01} and deleting the auxiliary arcs
gives an orientation-preserving ambient homeomorphism of the plane carrying the drawing to a
polygonal drawing preserving all crossings and cyclic orders at vertices and crossings (see also
\cite[Section~4.1]{Diestel} for the polygonal framework). Adding $\infty$ back to the unique
unbounded component of $\mathbb{R}^2\setminus X$ for any compact union $X$ of polygons induces
a frontier-preserving bijection between components of $\mathbb{R}^2\setminus X$ and components
of $S^2\setminus X$, so the planar polygon facts quoted below apply equally on $S^2$. Two
polygonal arcs \emph{cross} at an isolated common point that is interior to both if one of
them passes there from one side of the other to the other side. In a thrackle, two adjacent
edges have only their common end in common, and two independent edges have exactly one common
point, at which they cross.

We may and do assume in addition that every crossing lies in the interior of a segment of
each of the two edges, and that no three edges pass through one point other than a common
end. To see this, let $c$ be a point at which $k\ge2$ edges cross. Choose two concentric
closed discs $\Delta_1\subsetneq\Delta_2$ around $c$ small enough that the drawing meets
$\Delta_2$ only in straight radial segments ending at $c$, two for each of the $k$ edges
through $c$, such that the two segments of any two of these edges alternate around $c$. Let
$a_i,b_i\in\partial\Delta_2$ and $\bar a_i,\bar b_i\in\partial\Delta_1$ be the intersections
of the $i$-th edge with the two boundary circles. Choose distinct points
$a_i',b_i'\in\partial\Delta_1$ in small open arcs around $\bar a_i,\bar b_i$, preserving the
cyclic order of all $2k$ points on $\partial\Delta_1$ (hence pairwise alternation), such that
no three chords $[a_i',b_i']$ are concurrent; this is possible inductively, because after
placing the earlier chords their finitely many pairwise intersections inside $\Delta_1$
forbid only finitely many positions for $b_i'$. Inside $\Delta_2$, replace the $i$-th edge by
the three-segment polygonal arc $a_i\to a_i'\to b_i'\to b_i$. For sufficiently small angular
perturbations, the $2k$ segments $[a_i,a_i']$ and $[b_i,b_i']$ in the annulus
$\Delta_2\setminus\operatorname{int}(\Delta_1)$ are pairwise disjoint and meet the chords only
at $a_i',b_i'$, while inside $\operatorname{int}(\Delta_1)$ every pair of chords crosses once
in their interiors with no three concurrent. The result is a thrackle of the same graph with
the same rotation system, and we do this at every such point.

\begin{definition}\label{def:pattern}
The \emph{crossing pattern} of a thrackle of a graph $G$ consists of the following data.
\begin{itemize}
\item \emph{Signs.} For independent edges $e,f$ we put $\sgn(e,f)=+1$ if at their crossing
  $e$ passes from the left of $f$ to the right of $f$, and $\sgn(e,f)=-1$ otherwise. Thus
  $\sgn(f,e)=-{\sgn}(e,f)$.
\item \emph{Orders.} For every edge $e$, the linear order $<_e$ on $I(e)$ in which $f<_e g$
  if $e$, traversed from its tail to its head, meets $f$ before $g$.
\item \emph{Rotations.} For every vertex $u$, the counterclockwise cyclic order $\rot(u)$ of
  the edges at $u$. The family of all $\rot(u)$ is the \emph{rotation system}.
\end{itemize}
An \emph{abstract pattern} on $G$ is an arbitrary choice of such data: a sign
$\sgn(e,f)=-{\sgn}(f,e)\in\{+1,-1\}$ for any two independent edges $e,f$, a linear order $<_e$
on $I(e)$ for every edge $e$, and a rotation system.
\end{definition}

We extend $<_e$ to the two ends of $e$: the tail comes before, and the head after, all
elements of $I(e)$.

\subsection{Triangles}

\begin{definition}\label{def:triangle}
A \emph{triangle} of $G$ is a quadruple $\tau=(u;e_1,e_2;r)$ that consists of a vertex $u$,
two different edges $e_1,e_2$ at $u$, and an edge $r$ independent of both. Let an abstract
pattern be given. Let $s$ be one of $e_1,e_2,r$, and let $f\notin\{e_1,e_2,r\}$ be an edge
independent of $s$. We say that $f$ \emph{meets $s$ on $\tau$} if
\begin{itemize}
\item $s=r$ and $f$ lies between $e_1$ and $e_2$ in the order $<_r$, or
\item $s=e_i$ and $f$ lies between $u$ and $r$ in the order $<_{e_i}$; that is, $f<_{e_i}r$
  if $u=t(e_i)$, and $r<_{e_i}f$ if $u=h(e_i)$.
\end{itemize}
\end{definition}

\begin{figure}[tp]
\centering
\begin{minipage}[t]{0.43\textwidth}
  \vspace{0pt}
  \centering\includegraphics[width=\textwidth]{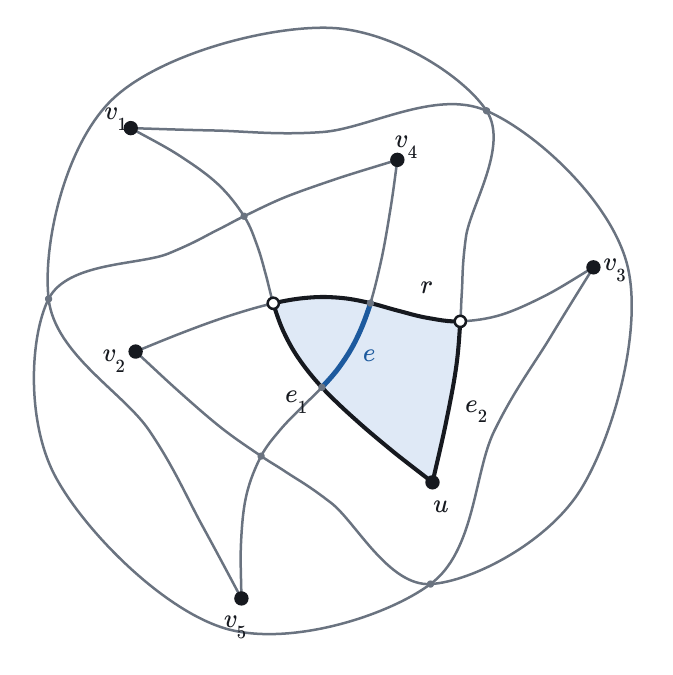}
  \caption{A thrackle of the $6$-cycle $v_1v_2\dots v_5u$. The nine crossings are marked;
  the two open circles are the corners of $\tau$ on $r$. The triangle $\tau=(u;e_1,e_2;r)$
  with $e_1=uv_1$, $e_2=uv_5$, $r=v_2v_3$: its sides (thick) bound the shaded region. The
  edge $e=v_4v_5$ meets two sides and is inside exactly between these two crossings; the
  other two edges meet no side, and $v_1,\dots,v_5$ are outside.}
  \label{fig:thrackle}
\end{minipage}\hfill
\begin{minipage}[t]{0.53\textwidth}
  \vspace{0pt}
  \centering\includegraphics[width=\textwidth]{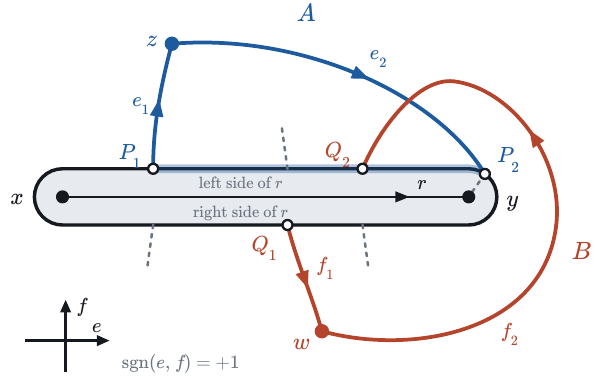}
  \caption{The sphere cut open along the edge $r$ from $x$ to $y$; the rest is the region
  $D$, whose boundary is the boundary of the grey hole. An edge that crosses $r$ becomes two
  legs (the second one is dotted); $e_2$ ends at $y$ and is one leg, which arrives on the arc
  around $y$. The legs of $e_1,e_2$ at $z$ form the path $A$ from $P_1$ to $P_2$, the legs of
  $f_1,f_2$ at $w$ the path $B$ from $Q_1$ to $Q_2$; $(P_1,P_2)$ is light blue. Bottom left:
  the sign of a crossing.}
  \label{fig:cut}
\end{minipage}
\end{figure}

In a thrackle, the part of $e_1$ between $u$ and its crossing with $r$, the corresponding part
of $e_2$, and the part of $r$ between its crossings with $e_1$ and $e_2$ are the \emph{sides}
of $\tau$. Two edges have only one common point, so the union of the sides is a simple closed
polygon $\Gamma_\tau$ (Figure~\ref{fig:thrackle}), and $f$ meets $s$ on $\tau$ exactly if the
crossing of $f$ and $s$ lies on $\Gamma_\tau$.

\begin{condT}
For every triangle $\tau=(u;e_1,e_2;r)$ there are \emph{colours} in $\FF=\{0,1\}$, namely
\begin{itemize}
\item a colour $c(z)$ for every vertex $z\ne u$, and
\item a colour $c(e,f)=c(f,e)$ for any two independent edges $e,f\notin\{e_1,e_2,r\}$,
\end{itemize}
with the following property. For an edge $e\notin\{e_1,e_2,r\}$, the \emph{coloured points}
of $e$ are its ends other than $u$, with colour $c_e(z):=c(z)$, and the edges
$f\in I(e)\setminus\{e_1,e_2,r\}$, which stand for the crossings of $e$ with them, with colour
$c_e(f):=c(e,f)$; they are compared by $<_e$. If $p<_e q$ are coloured points of $e$, then
\[
  c_e(p)+c_e(q)\;=\;\bigl|\{\,s\in\{e_1,e_2,r\}\cap I(e)\;:\;p<_e s<_e q
  \text{ and $e$ meets $s$ on $\tau$}\,\}\bigr| \qquad\text{in }\FF .
\]
\end{condT}

In words: the vertices other than $u$ and the crossing points of the edges other than
$e_1,e_2,r$ are coloured with two colours, in such a way that along each of these edges the
colour changes exactly where the edge meets a side of $\tau$. It suffices to require the
equation for neighbouring coloured points of $e$, since the equation for two other points is
the sum of such equations. For a given abstract pattern and a given triangle, the displayed
equations form a system of linear equations over $\FF$ in the colours, and \textup{(T)} says
that each of these systems has a solution.

\begin{lemma}\label{lem:T}
The crossing pattern of every thrackle satisfies \textup{(T)}.
\end{lemma}

\begin{proof}
Let $\tau=(u;e_1,e_2;r)$ be a triangle. By the Jordan curve theorem for polygons,
$S^2\setminus\Gamma_\tau$ has exactly two components, and each of them has all of
$\Gamma_\tau$ on its boundary \cite[Theorem~4.1.1]{Diestel}. So two points close to an
interior point of a segment of $\Gamma_\tau$, on different sides of the segment, lie in
different components. Give a point off $\Gamma_\tau$ the colour $1$ if it lies
in a fixed one of the components, and the colour $0$ otherwise. The only vertex on
$\Gamma_\tau$ is $u$: no edge passes through a vertex other than its ends, and the other ends
of $e_1$ and $e_2$ and both ends of $r$ do not lie on the sides. A crossing of two edges that
are not among $e_1,e_2,r$ does not lie on $\Gamma_\tau$, because no three edges pass through
one point. So all the points that have to be coloured lie off $\Gamma_\tau$, and we give them
their colours. Now let $e\notin\{e_1,e_2,r\}$ be an edge. Apart from a possible end at $u$,
the points of $e$ on $\Gamma_\tau$ are its crossings with those $s\in\{e_1,e_2,r\}$ that it
meets on $\tau$. None of them is $u$, because no edge passes through a vertex other than its
ends, and none is $e_1\cap r$ or $e_2\cap r$, because no three edges pass through one point.
So each of them lies in the interior of a segment of $\Gamma_\tau$, and $e$ crosses this
segment there and passes from one component to the other. Between two consecutive ones $e$
stays in one component. So the colours of two coloured points of $e$ differ exactly if $e$
meets an odd number of sides between them, which is the required property.
\end{proof}

\subsection{Cuts}

Fix an edge $r$, with tail $x$ and head $y$. The next definition describes in terms of an
abstract pattern what is seen when the sphere is cut open along $r$ (Figure~\ref{fig:cut}).
Its terms are named after what they are in a drawing; for an abstract pattern they are
formal, a leg being a pair of an edge and one of its ends.

\begin{definition}\label{def:legs}
Let $e\ne r$ be an edge.
\begin{itemize}
\item If $e$ is adjacent to $r$, then $e$ has one \emph{leg}, namely $e$ itself. It is
  \emph{attached} to the end of $e$ that is not on $r$, and it \emph{ends at the corner}
  $x$ or $y$, the common end of $e$ and $r$.
\item If $e$ is independent of $r$, then $e$ has two legs: the part from $t(e)$ to its
  crossing with $r$, attached to $t(e)$, and the part from that crossing to $h(e)$, attached
  to $h(e)$. If $\sgn(e,r)=+1$, the leg attached to $t(e)$ \emph{ends on the left side} of
  $r$ and the leg attached to $h(e)$ \emph{ends on the right side}; if $\sgn(e,r)=-1$, it is
  the other way round.
\end{itemize}
Thus for a vertex $z\notin\{x,y\}$ every edge $e$ at $z$ has exactly one leg attached to $z$.
We write $E(e,z)$ for the end of this leg, and we say that an edge $f\in I(e)$ \emph{meets
this leg} if $e$ is adjacent to $r$, or $z=t(e)$ and $f<_e r$, or $z=h(e)$ and $r<_e f$.

The ends of all legs are arranged in a cyclic order, by listing
\begin{enumerate}
\item the ends on the left side of $r$, in the order $<_r$ of their edges;
\item the ends at the corner $y$, their edges in the order opposite to $\rot(y)$, beginning
  with the edge that precedes $r$ in $\rot(y)$ (in a drawing: clockwise around $y$, starting
  after $r$);
\item the ends on the right side of $r$, in the order opposite to $<_r$;
\item the ends at the corner $x$, their edges in the order opposite to $\rot(x)$, beginning
  with the edge that precedes $r$ in $\rot(x)$.
\end{enumerate}
For different leg ends $P,Q,X$ we write $X\in(P,Q)$ if $X$ comes strictly between $P$ and $Q$
on the way from $P$ to $Q$ in this cyclic order.
\end{definition}

For a statement $S$ we write $[S]=1$ if $S$ holds and $[S]=0$ otherwise.

\begin{condK}
For every edge $r$, with tail $x$ and head $y$, and with the notation of
Definition~\ref{def:legs}:
\begin{itemize}
\item[\textup{(K1)}] If $z\notin\{x,y\}$ is a vertex and $a,b,c$ are edges at $z$ that occur
  in this order in $\rot(z)$, then $E(b,z)\in\bigl(E(a,z),E(c,z)\bigr)$.
\item[\textup{(K2)}] Let $z\ne w$ be vertices not in $\{x,y\}$, let $e_1\ne e_2$ be edges at
  $z$ and $f_1\ne f_2$ edges at $w$, and put $P_i=E(e_i,z)$ and $Q_i=E(f_i,w)$. Then
  \begin{equation}\label{eq:chord}
    \sum_{(e,f)}\varepsilon_z(e)\,\varepsilon_w(f)\,\sgn(e,f)
    \;=\;[\,Q_1\in(P_1,P_2)\,]-[\,Q_2\in(P_1,P_2)\,],
  \end{equation}
  where the sum is over the pairs $(e,f)\in\{e_1,e_2\}\times\{f_1,f_2\}$ of independent edges
  such that $f$ meets the leg of $e$ attached to $z$ and $e$ meets the leg of $f$ attached to
  $w$. Here $\varepsilon_z(e_1)=+1$ if $e_1$ is directed towards $z$ and $-1$ otherwise,
  $\varepsilon_z(e_2)=+1$ if $e_2$ is directed away from $z$ and $-1$ otherwise, and
  $\varepsilon_w(f_1)$, $\varepsilon_w(f_2)$ are defined in the same way at $w$.
\end{itemize}
\end{condK}

In words: the two legs at $z$ form a path $A$ from $P_1$ through $z$ to $P_2$, and the two
legs at $w$ form a path $B$ from $Q_1$ to $Q_2$. The left-hand side of \eqref{eq:chord}
counts the crossings of $A$ and $B$ with signs, and the right-hand side says what this number
must be: $\pm1$ if the ends of $B$ separate those of $A$ on the boundary, and $0$ if not. In
Figure~\ref{fig:cut}, $(P_1,P_2)$ contains $Q_2$ and not $Q_1$, so the right-hand side is
$-1$; and indeed $A$ and $B$ cross once, $A$ passing from the right of $B$ to its left. The
next lemma is the fact behind this.

\begin{lemma}\label{lem:chord}
Let $C\subset S^2$ be a simple closed polygon and $D$ the closure of one of the two
components of $S^2\setminus C$. Direct $C$ so that $D$ lies on its left, write $\partial D$
for $C$, and for $P\ne Q$ on $\partial D$ let $(P,Q)$ be the open arc of $\partial D$ from $P$
to $Q$. Let $A$ be a simple polygonal arc in $D$ from $P_1$ to $P_2$ that meets $\partial D$
exactly in its two ends.
\begin{itemize}
\item[\textup{(a)}] $D\setminus A$ has exactly two components. One of them, the \emph{right
  side} of $A$, contains $(P_1,P_2)$ and the points of $D$ that lie close to an interior
  point of $A$ on its right; the other one, the \emph{left side}, contains $(P_2,P_1)$ and
  the points close to an interior point of $A$ on its left.
\item[\textup{(b)}] Let $B$ be a polygonal arc in $D$ from $Q_1$ to $Q_2$, where
  $Q_1,Q_2\in\partial D\setminus\{P_1,P_2\}$, which has finitely many points in common with
  $A$ and crosses $A$ at each of them. Call a common point \emph{positive} if $A$ passes
  there from the left of $B$ to the right of $B$, and \emph{negative} otherwise. Then the
  number of positive points minus the number of negative points is
  $[\,Q_1\in(P_1,P_2)\,]-[\,Q_2\in(P_1,P_2)\,]$.
\end{itemize}
\end{lemma}

\begin{proof}
(a) The set $\partial D\cup A$ is the union of three polygonal arcs from $P_1$ to $P_2$ that
are disjoint except for their ends: $A$ and the closures of $(P_1,P_2)$ and $(P_2,P_1)$. Its
complement in $S^2$ has exactly three components, and each of them is bounded by two of the
three arcs \cite[Lemma~4.1.2(i)]{Diestel}. The set $S^2\setminus D$ is a component of
$S^2\setminus\partial D$ and does not meet $A$, so it is one of the three, the one bounded by
the two arcs of $\partial D$. Hence $D\setminus A$ has exactly two components: the component
bounded by $A$ and $(P_1,P_2)$ together with the arc $(P_1,P_2)$, which we call $R$, and the
component bounded by $A$ and $(P_2,P_1)$ together with the arc $(P_2,P_1)$, which we call
$L$. Every interior point of $A$ lies on the boundary of both, so the points close to it on
the two sides of $A$ do not all lie in the same one of $R$ and $L$. Choosing a sufficiently
thin one-sided polygonal collar inside $\operatorname{int}(D)\setminus A$ along the open
interior of $A$ shows that the points close to the interior of $A$ on its right form a
connected subset of $D\setminus A$, so they all lie in the same one of $R$ and $L$, and
likewise for the points on its left. Take a small open disc $U$ around $P_1$ that meets
$\partial D\cup A$ in three straight radial segments, belonging to $(P_2,P_1)$, $(P_1,P_2)$
and $A$. Since $D$ is on the left of $\partial D$, the arc $A$ leaves $P_1$ into $D$ to the
left of $\partial D$, so the open sector of $U$ between $A$ and $(P_1,P_2)$ lies on the right
of $A$; together with $U\cap(P_1,P_2)$ it is a connected subset of $D\setminus A$ meeting
$(P_1,P_2)\subset R$, hence lies in $R$. Thus $R$ is the right side and $L$ is the left side.

(b) At a positive point $B$ passes from the right side of $A$ to the left side, at a negative
point from the left side to the right side, and elsewhere $B$ stays on one side. So the
difference in question is
$[\,Q_1\text{ is on the right side}\,]-[\,Q_2\text{ is on the right side}\,]$, and by (a) a
point of $\partial D$ other than $P_1,P_2$ is on the right side exactly if it lies in
$(P_1,P_2)$.
\end{proof}

\begin{lemma}\label{lem:K}
The crossing pattern of every thrackle satisfies \textup{(K)}.
\end{lemma}

\begin{proof}
Fix $r$. Every edge other than $r$ has at most one point in common with $r$ and is straight
near this point. We build a closed polygonal neighbourhood $N$ of $r$ in two scales. First
choose small disjoint closed convex polygonal discs $B_x,B_y$ centred at $x$ and $y$, small
enough that neither meets any crossing, any other vertex, any edge not incident to its centre,
or any bend of $r$ or of an edge incident to its centre; thus $B_x$ and $B_y$ meet $r$ and each
edge adjacent to $r$ in a single radial segment from the centre to the boundary. Outside $\operatorname{int}(B_x)\cup\operatorname{int}(B_y)$,
every edge adjacent to $r$ and every vertex other than $x,y$ has positive distance from $r$,
and every crossing of an independent edge with $r$ lies in the interior of a segment of $r$
(away from its bends). Therefore we may choose $\varepsilon$ much smaller than the radii of
$B_x,B_y$ and form a thin closed polygonal collar $S$ of half-width $\varepsilon$ along $r$
(mitred at the interior bends of $r$) that misses all vertices other than $x,y$ and all edges
adjacent to $r$ outside $B_x\cup B_y$, and meets each edge crossing $r$ in a single straight
segment joining the part of $\partial S$ on the left of $r$ to the part on its right, pairwise
disjoint from one another and from $B_x,B_y$. Put $N=B_x\cup S\cup B_y$; then $N$ is bounded
by a simple closed polygon, contains $r$ in its interior, and meets the drawing solely in
these crossing segments across $S$ and the radial segments of adjacent edges inside $B_x$ and
$B_y$. Let $D$
be the closure of $S^2\setminus N$, and direct $\partial D=\partial N$ so that $D$ lies on its
left. Then $\partial D$ runs along the left side of $r$ from $B_x$ to $B_y$, around $y$ along
$\partial B_y$, along the right side of $r$ from $B_y$ to $B_x$, and around $x$ along
$\partial B_x$. Inside $D$ every leg is an arc from
the vertex to which it is attached to a point of $\partial D$. By the definition of the
signs, a leg that ends on the left side of $r$ reaches $\partial D$ on the stretch along the
left side, and a leg that ends on the right side on the stretch along the right side. The
segments in $S$ are disjoint, so on the stretch along the left side these points follow each
other in the order of the crossings on $r$ from $x$ to $y$, which is the order $<_r$, and on
the stretch along the right side in the opposite order. By construction of $B_x$ and $B_y$, a
leg that ends at a corner reaches $\partial D$ on the arc of $\partial B_x$ or $\partial B_y$
around that corner. Around $y$, and likewise around $x$, the curve
$\partial D$ turns clockwise from one side of $r$ to the other, so it meets the other edges
at that vertex in clockwise order, starting after $r$. Hence the points in which the legs
reach $\partial D$ lie on $\partial D$ in the cyclic order of Definition~\ref{def:legs}. We
identify $E(e,z)$ with the corresponding point.

(K1) Let $A$ be the arc formed by the legs of $a$ and $c$ attached to $z$, directed from
$E(a,z)$ through $z$ to $E(c,z)$. Near $z$, the right of $A$ is the sector that is swept in
turning counterclockwise from $a$ to $c$. As $a,b,c$ occur in this order in $\rot(z)$, the
edge $b$ leaves $z$ in this sector, so its leg starts on the right of $A$; and it has no
further point in common with $A$, because adjacent edges meet only in their common end. By
Lemma~\ref{lem:chord}(a) it ends in $\bigl(E(a,z),E(c,z)\bigr)$.

(K2) Let $A$ be the arc formed by the legs of $e_1$ and $e_2$ attached to $z$, directed from
$P_1$ through $z$ to $P_2$, and $B$ the arc formed by the legs of $f_1$ and $f_2$ attached to
$w$, directed from $Q_1$ through $w$ to $Q_2$. They are simple arcs in $D$ that meet
$\partial D$ exactly in their ends, and the four ends are different. We claim that a leg $M$
of $e$ attached to $z$ and a leg $M'$ of $f$ attached to $w$ have a point of $D$ in common
only if $e$ and $f$ are independent and cross on these legs. If $e=f$, then $M$ and $M'$ are
the two legs of one edge, which are disjoint in $D$. If $e$ and $f$ are adjacent, their only
common point is their common end $v$. If $v$ is $x$ or $y$, the two legs reach $\partial D$
in different points. Otherwise $v$ lies, among the legs of $e$, only on the one attached to
$v$, and likewise for $f$; as $z\ne w$, it does not lie on both $M$ and $M'$. This proves the
claim. So the common points of $A$ and $B$ are exactly the crossings that are counted in
\eqref{eq:chord}. Such a crossing, of $e$ with $f$, is positive in the sense of
Lemma~\ref{lem:chord}(b) if and only if $\varepsilon_z(e)\,\varepsilon_w(f)\,\sgn(e,f)=+1$,
because $\varepsilon_z(e)$ and $\varepsilon_w(f)$ record whether $A$ and $B$ run along $e$
and $f$ in their directions or against them. So \eqref{eq:chord} is
Lemma~\ref{lem:chord}(b).
\end{proof}

\begin{proposition}\label{prop:necessity}
The crossing pattern of every thrackle satisfies \textup{(T)} and \textup{(K)}.
\end{proposition}

\begin{proof}
Lemmas~\ref{lem:T} and~\ref{lem:K}.
\end{proof}

Only this implication is used below. Whether an abstract pattern that satisfies \textup{(T)}
and \textup{(K)} comes from a drawing plays no role. It need not: for a tree with six
vertices there are $72$ such patterns and $48$ thrackles (Section~\ref{sec:trust}).

\emph{Example: refuting $C_4$ by \textup{(K2)}.}
To see \textup{(K2)} in action, let $C_4$ be the $4$-cycle $v_1v_2v_3v_4$ with directed edges
$e_1=v_1v_2$, $e_2=v_2v_3$, $e_3=v_3v_4$ and $e_4=v_4v_1$. Suppose an abstract pattern on $C_4$
satisfies \textup{(K2)}, and take the cut edge $r=e_1$ (from $x=v_1$ to $y=v_2$). At $z=v_3$
and $w=v_4$, take the pairs of legs $(e_2,e_3)$ and $(e_4,e_3)$, with ends $P_1=E(e_2,v_3)$,
$P_2=E(e_3,v_3)$, $Q_1=E(e_4,v_4)$ and $Q_2=E(e_3,v_4)$. By Definition~\ref{def:legs}, $P_1$
lies at corner $y$, $Q_1$ lies at corner $x$, and $P_2,Q_2$ lie on opposite sides of $r$. Thus
the cyclic order of the four ends is either $(P_2,P_1,Q_2,Q_1)$ (when $\sgn(e_3,r)=+1$, so
$(P_1,P_2)$ contains both $Q_1$ and $Q_2$) or $(Q_2,P_1,P_2,Q_1)$ (when $\sgn(e_3,r)=-1$, so
$(P_1,P_2)$ contains neither). In both cases the right-hand side of \eqref{eq:chord} is $0$. On
the left-hand side, among the four pairs in $\{e_2,e_3\}\times\{e_4,e_3\}$ only $(e_2,e_4)$ is
independent, and since both $e_2$ and $e_4$ are adjacent to $r$, each meets the leg of the
other. Hence the left-hand side consists of the single term
$\varepsilon_{v_3}(e_2)\,\varepsilon_{v_4}(e_4)\,\sgn(e_2,e_4)=\pm1$, a contradiction. Thus
$C_4$ admits no abstract pattern satisfying \textup{(K2)}---recovering directly from
Proposition~\ref{prop:necessity} that $C_4$ is not thrackleable \cite[Lemma~2.1(i)]{LPS97}
(while \textup{(T)} holds vacuously, as $C_4$ has no triangles).

\begin{remark}\label{rem:lean}
Statement~\textup{(E)} of Section~\ref{sec:computation}, which connects \textup{(T)} and
\textup{(K)} with the formulas, is proved in the standalone Lean~4 \cite{Lean4} development
\nolinkurl{lean/formula/} of the repository named at the end, using no library besides Lean's
own. Separately, Lemma~\ref{lem:T} has also been formalised in Lean for polygonal drawings in
$\mathbb{R}^2$ in the general position of Section~\ref{sec:drawings}, on top of the
Mathlib-based formalisation \cite{Begue} of the Jordan--Sch\"onflies theorem (the colour of a
point says whether it lies inside $\Gamma_\tau$, and two coloured points of an edge have the
same colour if and only if the edge meets an even number of sides of $\tau$ between them),
together with exploratory Lean formalisations of Lemma~\ref{lem:K} from an explicit cut-collar
interface and of the converse of~\textup{(E)}. These Mathlib-dependent exploratory developments
are not formally linked to \nolinkurl{lean/formula/} (extracting a \nolinkurl{Thrackle.Pattern}
from a polygonal drawing and formalising Lemma~\ref{lem:K} directly from drawings remain open)
and are omitted from the standalone reproducibility package so that it builds without external
dependencies. Accordingly, Theorem~\ref{thm:P16} relies on the paper proofs of
Lemmas~\ref{lem:T} and~\ref{lem:K}.
\end{remark}

\subsection{Symmetries}

The two operations of the next lemma are what happens to the crossing pattern of a drawing
when the direction of an edge is changed and when the drawing is reflected.

\begin{lemma}\label{lem:symmetry}
Let an abstract pattern on $G$ be given.
\begin{itemize}
\item[\textup{(a)}] Let $g$ be an edge. Reverse the direction of $g$, replace $\sgn(g,f)$ and
  $\sgn(f,g)$ by their negatives for all $f\in I(g)$, and replace $<_g$ by the opposite
  order. The new pattern satisfies \textup{(T)} and \textup{(K)} with respect to the new
  directions if and only if the given one does with respect to the old ones.
\item[\textup{(b)}] Replace all signs by their negatives and every $\rot(u)$ by its reverse,
  and keep the orders. The new pattern satisfies \textup{(T)} and \textup{(K)} if and only if
  the given one does.
\end{itemize}
Consequently, whether $G$ has an abstract pattern with a given rotation system that satisfies
\textup{(T)} and \textup{(K)} does not depend on the directions of the edges, and it does not
change when the rotation system is reversed or transported by an automorphism of $G$.
\end{lemma}

\begin{proof}
(a) Condition \textup{(T)} does not involve the signs. Reversing $g$ exchanges the tail and
the head of $g$ and reverses $<_g$ together with its extension to the two ends. So it changes
neither which edges lie between $u$ and $r$ in $<_g$ (if $g$ is $e_1$ or $e_2$), nor which
lie between $e_1$ and $e_2$ (if $g=r$), nor which edges lie between two coloured points of
$g$; hence \textup{(T)} is unchanged. For \textup{(K)}, fix $r$. If $g=r$, then $x$ and $y$
are exchanged, all $\sgn(e,r)$ change, and $<_r$ is reversed. So the legs that ended on the
left side of $r$ now end on the right side, and conversely, and the four items of the list in
Definition~\ref{def:legs} appear in the order 3, 4, 1, 2, each with its old internal order:
the cyclic order of the leg ends is the same. Nothing else in \textup{(K1)} and \textup{(K2)}
refers to the direction of $r$. If $g\ne r$ is independent of $r$, each of its two legs
remains attached to the same vertex $z$ and ends on the same side of $r$, because both
$\sgn(g,r)$ and the role of $z$ as tail or head have changed; and an edge $f$ meets this leg
if and only if it did before, because both $<_g$ and the role of $z$ have changed. If $g$ is
adjacent to $r$, nothing in Definition~\ref{def:legs} changes. In the last two cases the
terms of \eqref{eq:chord} that contain $g$ are unchanged, since $\varepsilon_z(g)$ and
$\sgn(g,f)$ both change their sign.

(b) Condition \textup{(T)} involves neither signs nor rotations. For \textup{(K)}, fix $r$.
The legs that ended on the left side of $r$ now end on the right side, and conversely, and
the orders at the two corners are reversed. So the new list of Definition~\ref{def:legs}
consists of the old items 3, 2, 1, 4, each in reversed order; read backwards, it is the old
list up to a cyclic shift. Thus the cyclic order of the leg ends is reversed. In
\textup{(K1)}, the edges $a,b,c$ occur in this order in the new rotation at $z$ if and only
if $c,b,a$ do in the old one, and $E(b,z)$ comes between $E(a,z)$ and $E(c,z)$ on the way
from $E(a,z)$ in the new cyclic order if and only if it does on the way from $E(c,z)$ in the
old one. In \textup{(K2)} the left-hand side of \eqref{eq:chord} changes its sign, and so
does the right-hand side, because $(P_1,P_2)$ is replaced by $(P_2,P_1)$ and each of $Q_1$,
$Q_2$ lies in exactly one of these two.

The last statement follows from (a) for the directions and from (b) for reversal. The
conditions do not depend on the names of the vertices and edges. So an automorphism of $G$
transports an abstract pattern that satisfies them, together with the directions of the
edges, to one that satisfies them, and (a) then restores the original directions.
\end{proof}

\section{The finite verification}\label{sec:check}

\subsection{The cases}

\begin{figure}[tp]
\centering
\includegraphics[width=0.74\textwidth]{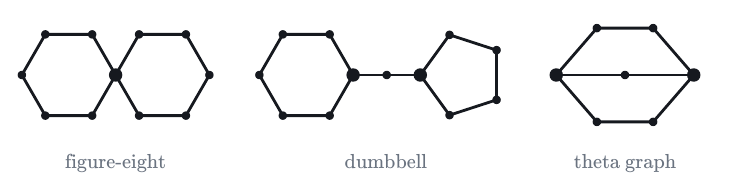}
\caption{A figure-eight, a dumbbell and a theta graph.}
\label{fig:shapes}
\end{figure}

A \emph{figure-eight} consists of two cycles with exactly one common vertex; up to
isomorphism it is given by the lengths $p\le q$ of the cycles, and it has $p+q-1$ vertices. A
\emph{dumbbell} consists of two disjoint cycles and a path that joins them and has only its
ends on the cycles; it is given by the lengths $p\le q$ of the cycles and the number
$\ell\ge1$ of edges of the path, and it has $p+q+\ell-1$ vertices. A \emph{theta graph}
consists of two vertices joined by three paths that are disjoint except for their ends
(Figure~\ref{fig:shapes}); it is given by the numbers $1\le a\le b\le c$ of edges of the paths,
where $b\ge2$, it has $a+b+c-1$ vertices, and its cycles have the lengths $a+b$, $a+c$ and
$b+c$. These graphs have one more edge than vertices.

\begin{lemma}\label{lem:shapes}
Theorem~\ref{thm:P16} holds if and only if no figure-eight, dumbbell or theta graph with at
most $16$ vertices and without a cycle of length $4$ is thrackleable. Up to isomorphism there
are $244$ such graphs (Table~\ref{tab:cases}).
\end{lemma}

\begin{proof}
One direction is clear. Conversely, let $G$ be a thrackleable graph with at most $16$
vertices and more edges than vertices. Some component of $G$ has more edges than vertices. A
spanning tree of this component together with two further edges is a connected graph with one
more edge than vertices; repeatedly deleting vertices of degree $1$ from it yields a
connected graph $H$ with one more edge than vertices and minimum degree at least $2$. The
degrees of $H$ are at least $2$, and their sum exceeds twice the number of vertices by $2$.
So either one vertex has degree $4$, or two vertices have degree $3$, and all others have
degree $2$. In the first case $H$ is a figure-eight, and in the second case it is a theta
graph or a dumbbell, according to whether the two vertices of degree $3$ are joined by three
paths or by one. As a subgraph of $G$, the graph $H$ is thrackleable, so it has no cycle of
length $4$, because a cycle of length $4$ is not thrackleable \cite[Lemma~2.1(i)]{LPS97}. The
number $244$ is obtained by listing the parameters $p,q,\ell$ and $a,b,c$.
\end{proof}

With at most $12$ vertices there are $81$ such graphs; if cycles of length $4$ are allowed
there are $126$, which is the number of cases examined in \cite{Simon26}.

\begin{table}[tp]
\centering
\caption{The graphs of Lemma~\ref{lem:shapes} by number of vertices, and the computation of
Section~\ref{sec:computation}. ``Clauses'' is the number of clauses of the largest formula.
``Time'' is the summed elapsed time in seconds of solving and checking. For $5\le n\le14$ each
job ran the two formulas of one graph sequentially on one core ($114\,676$~s, about $32$ hours
in total, including \texttt{drat-trim} and the first Lean check); for $n=15$ each formula was
a separate job ($471\,075^*$~s, about $131$ hours recorded: $53$~h solving for $80$ formulas,
$74$~h \texttt{drat-trim} and $4$~h Lean for all $88$; the solve times of $8$ certificates
reused across a restart were not recorded); for $n=16$ each formula ran as a streamed
CaDiCaL~1.9.5 $+$ Lean \texttt{streamcheck} job ($1\,381\,476^\dagger$~s, about $384$
core-hours across $36.9$ hours of wall-clock time).}
\label{tab:cases}
{\setlength{\tabcolsep}{4.8pt}%
\begin{tabular}{@{}rrrrrrrr@{}}
\toprule
vertices & figure-eights & dumbbells & theta graphs & graphs & formulas & clauses & time\\
\midrule
5  & 1 & 0  & 0  & 1  & 2  & 2\,330     & 0\\
6  & 0 & 1  & 1  & 2  & 4  & 13\,004    & 0\\
7  & 1 & 1  & 2  & 4  & 8  & 32\,467    & 4\\
8  & 1 & 2  & 4  & 7  & 14 & 65\,080    & 12\\
9  & 2 & 3  & 5  & 10 & 20 & 115\,158   & 45\\
10 & 2 & 5  & 7  & 14 & 28 & 187\,688   & 224\\
11 & 3 & 7  & 9  & 19 & 38 & 288\,311   & 816\\
12 & 3 & 10 & 11 & 24 & 48 & 423\,206   & 3\,638\\
13 & 4 & 13 & 13 & 30 & 60 & 599\,148   & 20\,015\\
14 & 4 & 17 & 16 & 37 & 74 & 823\,508   & 89\,922\\
15 & 5 & 21 & 18 & 44 & 88 & 1\,104\,253 & 471\,075$^*$\\
16 & 5 & 26 & 21 & 52 & 104 & 1\,449\,946 & 1\,381\,476$^\dagger$\\
\midrule
all & 31 & 106 & 107 & 244 & 488 & & \\
\bottomrule
\end{tabular}}
\end{table}

The mirror image of a thrackle is a thrackle; its crossing pattern has the same orders, the
opposite signs, and the \emph{reversed} rotation system, in which every $\rot(u)$ is
reversed. An automorphism of $G$ carries a thrackle of $G$ to a thrackle of $G$ and
transports its rotation system.

\begin{lemma}\label{lem:rotations}
Let $G$ be a graph and $\mathcal R$ a set of rotation systems of $G$ that contains an
element of every orbit of the group generated by reversal and by the automorphisms of $G$.
If $G$ is thrackleable, then $G$ has a thrackle whose rotation system belongs to
$\mathcal R$. A figure-eight and a theta graph have two such orbits, and a dumbbell has one.
\end{lemma}

\begin{proof}
The first statement follows from the remarks before the lemma. A rotation system is
determined by the rotations at the vertices of degree at least $3$.

In a figure-eight let $a,a'$ be the edges of one cycle at the common vertex and $b,b'$ those
of the other cycle. Of the six cyclic orders of these four edges, four have $a$ and $a'$ next
to each other (the cycles \emph{touch}) and two have them separated by $b$ and $b'$ (the
cycles \emph{cross}). The two orders of the second kind are reverses of each other. Those of
the first kind are $(a,a',b,b')$, its reverse, and their images under the automorphism that
reverses the cycle through $a$ and so exchanges $a$ and $a'$. Every automorphism of a
figure-eight fixes the unique vertex of degree $4$ and preserves the partition
$\{\{a,a'\},\{b,b'\}\}$ of its incident edges into the two cycles, and reversal preserves
adjacency in a cyclic order; hence the touching and crossing orders form two distinct orbits.

In a theta graph each of the two vertices of degree $3$ has two rotations, and reversal
changes both. So there are two orbits under reversal, according to whether the three paths
leave the two vertices in the same cyclic order or in opposite cyclic orders. An automorphism
permutes the three paths and may exchange the two vertices; neither changes whether the
two cyclic orders are the same or opposite.

In a dumbbell each of the two vertices of degree $3$ has two rotations as well. Reversal
changes both, and the automorphism that reverses one of the two cycles changes one of them. So
all four rotation systems form one orbit.
\end{proof}

For each graph $G$ of Lemma~\ref{lem:shapes} we fix a set $\mathcal R(G)=\{\rho_0,\rho_1\}$
of two rotation systems that contains an element of every orbit:
\begin{itemize}
\item for a figure-eight, the cycles touch in $\rho_0$ and cross in $\rho_1$;
\item for a theta graph, the three paths leave the two vertices of degree $3$ in the same
  cyclic order in $\rho_0$ and in opposite cyclic orders in $\rho_1$;
\item for a dumbbell, $\rho_0$ and $\rho_1$ differ at exactly one of the two vertices of
  degree $3$.
\end{itemize}
For a dumbbell one rotation system would suffice; we treated two so that all graphs are
handled in the same way. By Lemmas~\ref{lem:rotations} and~\ref{lem:symmetry} it does not
matter which representatives are chosen. The files of the computation call the two systems
\texttt{rot0} and \texttt{rot1}, and a figure-eight a \texttt{wedge}.

Half of these rotation-system pairs are already ruled out without computation by the mod-$2$
crossing-parity lemmas of Lov\'asz, Pach and Szegedy \cite[Section~2]{LPS97}; we recast them
in our notation as an independent analytical cross-check (and to identify the $40$ distinct
$n=16$ cases that are not settled by parity).

\begin{lemma}[{\cite[Lemmas~2.1(ii), 2.2 and~2.3]{LPS97}}]\label{lem:parity-all}
Every general-position polygonal thrackle on the sphere satisfies:
\begin{itemize}
\item[\textup{(a)}] for a figure-eight with cycle lengths $p,q\ge3$ and rotation system
  $\rho\in\{\rho_0,\rho_1\}$, $(pq-4)+\mathbf{1}_{\rho=\rho_1}\equiv 0\pmod 2$
  \textup{(}\cite[Lemma~2.2]{LPS97}\textup{)};
\item[\textup{(b)}] for a dumbbell with cycle lengths $p,q\ge3$ and path length $\ell\ge1$,
  $pq\equiv 0\pmod 2$ \textup{(}\cite[Lemma~2.1(ii)]{LPS97}\textup{)};
\item[\textup{(c)}] for a theta graph with path lengths $1\le a\le b\le c$ \textup{(}$b\ge2$\textup{)}
  and rotation system $\rho\in\{\rho_0,\rho_1\}$, $ab+bc+ca+\mathbf{1}_{\rho=\rho_0}\equiv 0\pmod 2$
  \textup{(}\cite[Lemma~2.3]{LPS97}\textup{)}.
\end{itemize}
In particular, among the $488$ pairs $(G,\rho)$ of Lemma~\ref{lem:shapes}, exactly $250$ are
excluded unconditionally by parity \textup{(}$50$ of the $104$ at $n=16$: $5$ figure-eights,
$24$ odd--odd dumbbell cases and $21$ theta cases\textup{)}, settling $12$ of the $52$ graphs
at $n=16$ \textup{(}the odd--odd dumbbells\textup{)}. Together with Lemma~\ref{lem:rotations}
for the remaining $14$ dumbbells at $n=16$, each of the other $40$ graphs at $n=16$ leaves one
distinct case requiring SAT refutation.
\end{lemma}

\begin{proof}
We include a short self-contained proof in our notation for completeness. Because
$H_1(S^2;\FF)=0$, any two closed polygonal curves on $S^2$ meeting transversely cross an even
number of times.
For \textup{(b)}, the two cycles are vertex-disjoint closed curves that cross $pq$ times, so
$pq\equiv 0\pmod 2$.
For \textup{(a)}, pushing one cycle slightly off the degree-$4$ hub inside a small
crossing-free disc adds $0$ crossings with the other cycle under $\rho_0$ (touching) and $1$
under $\rho_1$ (crossing), on top of the $pq-4$ crossings between independent edges outside
the disc.
For \textup{(c)}, let $A$ be a shortest path (of length $a$), orient all three paths from one
degree-$3$ vertex $u$ to the other $v$, and name the remaining two paths $B,C$ (of lengths
$b,c\ge2$, in some order) so that $\rot(u)=(A_u,B_u,C_u)$ for the incident edges $A_u,B_u,C_u$
at $u$ (and $A_v,B_v,C_v$ at $v$). Let $\gamma_1=A\cup C$, and form $\gamma_2=B\cup C'$
by shifting a parallel copy $C'$ slightly to the right of $C$ outside small crossing-free
discs $U_u,U_v$ around $u,v$. Each self-crossing of $C$ produces $2\equiv 0\pmod 2$ crossings
between $C$ and $C'$. Since $b,c\ge2$, the end edges $B_u\ne B_v$ and $C_u\ne C_v$ are
distinct even when $a=1$, so outside $U_u\cup U_v$ the independent edge pairs between $A,C'$,
$A,B$ and $C,B$ contribute $(ac-2)+(ab-2)+(bc-2)$ crossings (symmetric in $b$ and $c$). Inside $U_u$, $B_u$ immediately
follows $C_u$ clockwise (to the right of $C_u$ leaving $u$), so $C'$ joins $B_u$ with $0$
crossings. Inside $U_v$, $C'$ arrives immediately counterclockwise after $C_v$ (to the right
of $C_v$ entering $v$): under $\rho_0$, $\rot(v)=(C_v,A_v,B_v)$, so joining $C'$ to $B_v$
crosses $A_v$ once ($+1$), whereas under $\rho_1$, $\rot(v)=(C_v,B_v,A_v)$, so $C'$ joins
$B_v$ with $0$ crossings. Summing modulo $2$ gives $ab+bc+ca+\mathbf{1}_{\rho=\rho_0}\equiv 0\pmod 2$.
The counts follow immediately: each of the $31$ figure-eights and $107$ theta graphs loses one
rotation system, and $56$ of the $106$ dumbbells ($12$ of $26$ at $n=16$) have both cycles odd,
losing both rotation systems ($31+112+107=250$; at $n=16$, $5+24+21=50$).
\end{proof}

\subsection{The computation}\label{sec:computation}

There are $488$ pairs $(G,\rho)$ of a graph $G$ of Lemma~\ref{lem:shapes} and a rotation
system $\rho\in\mathcal R(G)$. Although Lemma~\ref{lem:parity-all} and
Lemma~\ref{lem:rotations} already eliminate over half of them, we refuted all $488$ uniformly
so that every case is certified by the same machine-checked pipeline. For each pair we show
that no abstract pattern on $G$ with rotation system $\rho$ satisfies \textup{(T)} and
\textup{(K)}.

\emph{Formulas.} Fix $G$ and $\rho$. An abstract pattern with rotation system $\rho$ is
described by Boolean unknowns: one for every unordered pair of independent edges, for its
sign, and one for every edge $e$ and every unordered pair $\{f,g\}\subseteq I(e)$, for the
statement $f<_e g$. For a graph with $16$ vertices these are $1562$ to $1586$ unknowns
($1256$ to $1278$ for $15$ vertices; about $1000$ for $14$ vertices). That the relations $<_e$
are linear orders, condition \textup{(K)} for every edge $r$, and condition \textup{(T)} for
every triangle, with further unknowns for the colours, are Boolean conditions on these
unknowns. In \textup{(K)}, the place of a leg end in the cyclic order of
Definition~\ref{def:legs} is given by its item in the list and its place within the item, so
that $X\in(P,Q)$ becomes an expression in the signs $\sgn(e,r)$ and the order $<_r$. In
\textup{(K1)} every three edges at $z$ are taken once, in the order of $\rot(z)$; the three
cyclic readings of such a triple give equivalent statements. In \textup{(K2)} every pair of
paths $A$, $B$ is taken once, in one direction each; this suffices, because reversing $A$ or
$B$, or exchanging them, changes the sign of both sides of \eqref{eq:chord}. In \textup{(T)},
the formula contains, for every edge $e$ other than $e_1,e_2,r$, the equations for the tail of
$e$ and each further coloured point of $e$; if an end of $e$ is $u$, which has no colour, a
further unknown takes the place of its colour. A program translates these conditions into a
formula $\Phi(G,\rho)$ in conjunctive normal form by the Tseitin transformation, with
auxiliary unknowns for the subexpressions; at $n=16$ each formula has $427\,636$ to $436\,389$
variables and $1\,419\,845$ to $1\,449\,946$ clauses ($3.0$~GB across all $104$ formulas). The
numbering of the vertices and edges and the directions of the edges are fixed in the program;
by Lemma~\ref{lem:symmetry} they do not matter.

The formulas were first written by a program in Python, and the solver was run on these
formulas. For the proof of the following statement the program was then written again in
Lean, operation by operation, so that it produces the same formulas: for all $488$ pairs
$(G,\rho)$ the two programs write the same file, byte for byte.
\begin{itemize}
\item[\textup{(E)}] Let $G$ be a graph with directed edges and a rotation system $\rho$.
  Every abstract pattern on $G$ with rotation system $\rho$ that satisfies \textup{(T)} and
  \textup{(K)} can be extended to a solution of the formula $\Phi(G,\rho)$ that the Lean
  program writes.
\end{itemize}
Statement \textup{(E)} is proved in Lean (theorem \nolinkurl{formula_sat}), for all graphs
and not only for the $488$ cases; the model for this step is the formal verification of the
empty hexagon number \cite{SubercaseauxEtAl24}. The proof follows the program: under the
assignment that belongs to the pattern, with the colours that \textup{(T)} provides, every
sub-expression that the program builds has the truth value that it should have; so every
statement of the formula is true, and the clauses hold when every auxiliary unknown is given
the truth value of its sub-expression. For this purpose abstract patterns and the conditions
\textup{(T)} and \textup{(K)} are stated in Lean; Section~\ref{sec:trust} says how this formal
statement relates to the one printed here. The converse of \textup{(E)} is not needed here.

\emph{Solving and checking for $5\le n\le 15$ (archived certificates).}
The satisfiability solver CaDiCaL \cite{BiereCadical} (version 1.9.5, called through PySAT
\cite{PySAT}, version 1.9.dev7) reports that none of the $384$ formulas for $n\le15$ has a
solution, writing a DRAT certificate for each. Every certificate was checked with
\texttt{drat-trim} \cite{DRATtrim} (version of 21 April 2024), in the mode accepting only
reverse unit propagation (RUP) steps, and rewritten in the LRAT format \cite{LRAT}, in which
every step names the clauses it uses. The rewritten certificate was then checked by the LRAT
checker of the standard library of Lean \cite{Lean4} (version 4.33.1), whose soundness is
proved in Lean's kernel (theorem \nolinkurl{check_sound}: if the checker accepts a certificate
for a formula, then the formula has no solution). Two Lean checks were performed for all
$384$ cases: first (\nolinkurl{lratcheck}) reading the DIMACS file written by the Python
program (verified byte-for-byte identical to \nolinkurl{formulaOf}); and second
(\texttt{formula check}) reading no formula file at all, building the formula directly with
\nolinkurl{formulaOf} (whose absence of zero literals is proved by \nolinkurl{formulaOf_noZero})
and running the LRAT checker on it (theorem \nolinkurl{no_pattern_of_lrat}). All $384$ certificates passed both checks: all $296$
with $n\le14$ ($24$ processor-hours, mostly \texttt{drat-trim}) and all $88$ with $n=15$ ($32$
recorded hours: $27$~h \texttt{drat-trim} replay for $63$ certificates, reusing the untrusted
LRAT files of the first pass for the $25$ largest, and under $5$~h for all $88$ Lean checks;
$9$~h elapsed). As a negative check at $n=15$, \texttt{formula check} rejects certificates
from the other rotation system or another graph while accepting the case's own certificate.

\emph{Streaming solving and checking for $n=16$.}
At $n=15$ loading a full rewritten LRAT file into Lean's in-memory checker took roughly
$5\times$ the file size ($22.1$~GiB RSS for a $4.5$~GiB file, implying $\sim31$~GiB for the
largest $6.8$~GB file), making full-file LRAT checking infeasible at $n=16$, where individual
proofs reach $18.4$~GiB. For all $104$ formulas at $n=16$ we therefore replaced the
\texttt{drat-trim} $+$ whole-file pipeline with direct streaming verification
(\texttt{verify\_stream.py}):
\begin{enumerate}
\item CaDiCaL~1.9.5 writes its proof directly in LRAT format, without \texttt{drat-trim}.
\item A compiled Lean program, \texttt{streamcheck} (\nolinkurl{Stream.lean}, $121$ lines,
  and \nolinkurl{StreamCheck.lean}, $249$ lines), builds the formula directly with
  \nolinkurl{formulaOf} (reading no formula file) and reads the
  LRAT proof one step at a time over a $1$~MiB pipe as the solver emits it, invoking the same
  verified step functions of Lean's standard-library LRAT checker. A kernel-checked soundness
  theorem (\nolinkurl{no_pattern_of_steps} in \nolinkurl{Stream.lean}) establishes that once
  \texttt{streamcheck} reaches an accepted empty-clause step (\texttt{VERIFIED(steps)}), no
  abstract pattern satisfies \textup{(T)} and \textup{(K)}.
\item Because deleted clauses are freed on the fly, peak memory of \texttt{streamcheck} stayed
  at $0.6$~GB for minute-scale cases and at most $2.2$~GB for $10+$-hour cases.
\end{enumerate}
All $104$ cases at $n=16$ returned \texttt{VERIFIED(steps)} with zero rejections and zero
satisfiable instances ($98$ in the main driver log \nolinkurl{machine1/stream_16.txt} and $6$
in \nolinkurl{machine1/copies_16.txt}; \nolinkurl{summary_16.txt} confirms all $104$ unique
cases with zero missing proofs). For every case the SHA-256 digest of the CNF file read by the
solver matches \nolinkurl{data/n16/SHA256SUMS} (identical to both the Lean and Python
encoders), and the SHA-256 digest of the streamed LRAT proof is recorded. Because CaDiCaL is
deterministic, eight short cases ($<1$~minute) solved a second time produced identical proof
digests (\nolinkurl{second_run_16.txt}). As a negative check (\nolinkurl{wrong_proofs_16.txt},
with both CaDiCaL~1.9.5 and CaDiCaL~2.1.2), \texttt{streamcheck} accepts the proof of
\nolinkurl{dumbbell_3_3_11_rot0} for that case and rejects it for the other rotation system,
for another graph, truncated to its first half, missing its final step, with one hint removed,
or with one literal negated.

\begin{proposition}[computer-assisted]\label{prop:unsat}
None of the $488$ formulas $\Phi(G,\rho)$ has a solution. Consequently, by \textup{(E)},
for each of the $244$ graphs $G$ of Lemma~\ref{lem:shapes} and each $\rho\in\mathcal R(G)$
no abstract pattern on $G$ with rotation system $\rho$ satisfies \textup{(T)} and
\textup{(K)}.
\end{proposition}

By Lemmas~\ref{lem:rotations} and~\ref{lem:symmetry} the same holds for every rotation
system of $G$.

\begin{proof}[Proof of Theorem~\ref{thm:P16}]
By Lemma~\ref{lem:shapes} it suffices to show that none of the $244$ graphs is thrackleable.
Suppose that $G$ is one of them and is thrackleable. By Lemma~\ref{lem:rotations} it has a
thrackle with a rotation system $\rho\in\mathcal R(G)$. The crossing pattern of this thrackle
is an abstract pattern with rotation system $\rho$, and by
Proposition~\ref{prop:necessity} it satisfies \textup{(T)} and \textup{(K)}. This contradicts
Proposition~\ref{prop:unsat}.
\end{proof}

Table~\ref{tab:cases} gives sizes and times. All computations ran on one machine, with an AMD
Ryzen Threadripper 2950X processor ($16$ cores) and $47$~GB of memory, several jobs at a time.
The $296$ cases with $n\le14$ took $32$ core-hours in the first pass ($25$~h for $n=14$,
certificates $14.2$~GB). The $88$ cases with $n=15$ took about $131$ recorded core-hours
($53$~h solving for $80$ formulas, $74$~h \texttt{drat-trim} and $4$~h first Lean check across
all $88$; DRAT certificates $31.8$~GB, largest $864$~MiB DRAT / $6.8$~GB LRAT). The $104$
cases with $n=16$ took $36.9$ hours of wall-clock time ($383.7$ summed core-hours across $12$
concurrent workers): $14$ cases finished in under $2$ minutes each (shortest $21$~s,
\nolinkurl{dumbbell_3_3_11_rot1}), while the other $90$ averaged $4.3$~hours (longest $14.5$~h,
\nolinkurl{dumbbell_5_7_5_rot0}; final case \nolinkurl{wedge_8_9_rot1} took $11\,437$~s). The
$104$ streamed proofs totalled $536\,290$~MiB ($524$~GiB) with $1.33$~billion
($1\,332\,525\,467$) added clauses, the largest being \nolinkurl{dumbbell_7_7_3_rot0} at
$18\,882$~MiB ($18.4$~GiB, $27.6$~million added clauses).

\subsection{What has to be trusted}\label{sec:trust}

Theorem~\ref{thm:P16} rests on three things.

The first is the mathematics of this paper: Proposition~\ref{prop:necessity} and
Lemmas~\ref{lem:shapes} and~\ref{lem:rotations}, with the facts quoted from \cite{Diestel},
\cite{LPS97} and \cite{MT01}. Of these, only Lemma~\ref{lem:T} has a full formal proof from
drawings (Remark~\ref{rem:lean}).

The second is the formal statement. What Lean's kernel has proved are the conditional theorems
\nolinkurl{no_pattern_of_lrat} ($n\le15$) and \nolinkurl{no_pattern_of_steps} ($n=16$):
whenever the compiled checker accepts a proof for \nolinkurl{formulaOf}, no abstract pattern
satisfies the conditions \emph{as they are stated in Lean}, for the graphs \emph{as they are
defined in Lean}. These formal definitions
take about $325$ lines (\nolinkurl{Spec.lean}, \nolinkurl{Graphs.lean} and the graph-helper
header of \nolinkurl{Conditions.lean}, plus \nolinkurl{Edges.lean} and the theorem
statements), together with the $121$-line streaming soundness module \nolinkurl{Stream.lean}
for $n=16$. They have to be compared with Section~\ref{sec:conditions} and
Lemma~\ref{lem:shapes} by reading. They follow the text closely. The differences in form are
these: edges are numbers, and signs and orders are functions on all natural numbers, while the
conditions refer to their values on edges only; the function \nolinkurl{Pattern.ofEdges} turns
signs and orders that have the properties of Definition~\ref{def:pattern} for the edges of the
graph into a pattern of the formal statement with the same values on the edges; ``$a,b,c$ occur
in this order in $\rot(z)$'' is expressed by the places of $a,b,c$ in the list $\rot(z)$, read
from any starting point; $\varepsilon_z(e)$ is defined by whether $z$ is the tail of $e$; the
sum in \textup{(K2)} has four terms, each of which is $0$ unless its pair is counted; and the
right-hand side of the equation of \textup{(T)} is the sum modulo $2$ of three truth values.
Well-formedness of all $488$ graph definitions ($5\le n\le16$: simple loopless graphs with
valid duplicate-free rotations) is verified both in Lean (\nolinkurl{speccheck instances}:
$488$ instances, $0$ problems) and externally by the enumeration check below, and
\nolinkurl{formulaOf_noZero} is proved in Lean (eliminating any runtime \nolinkurl{noZero}
hypothesis from \nolinkurl{no_pattern_of_lrat} and \nolinkurl{no_pattern_of_steps}). A formal statement that asked for more than \textup{(T)} and \textup{(K)} do
would make the result worthless, so we tested it. A program that is compiled from the Lean
definitions themselves evaluates every instance of \textup{(K1)}, \textup{(K2)} and
\textup{(T)} for a given pattern, with given colours; Lean has checked that a positive answer
of this program implies the formal statement for that pattern (theorem
\nolinkurl{satisfies_of_allOk}). The answer is positive for the crossing patterns of $318$
random thrackles of $159$ of the graphs of test~2 below, drawn by the program of test~1 that
uses none of the conditions. It is positive for $36\,853$ patterns of the formulas, in the
sense of test~1, on $111$ small graphs with rotation systems; for $84$ of these graphs they are
all patterns of the formula, among them the $5088$ patterns of the cycle of length~$8$. On
$7296$ patterns that were obtained from all these by one to three random changes, the formal
statement of \textup{(K)} and the direct implementation of test~4 give the same verdict for
each of the $59\,080$ choices of the edge $r$, and whenever that implementation finds colours
for a triangle, the program confirms them. On each of the $296$ cases with at most $14$
vertices we also took $20$ random abstract patterns, with random colours for every triangle.
For each of the $75\,360$ choices of $r$ the number of instances of \textup{(K1)} and
\textup{(K2)} that are false in the formal statement, and for each pattern the number of false
instances of \textup{(T)}, are the numbers counted directly from the conditions as printed
here; about half of the $768$ million instances are false. For three small patterns of the
formulas, on the cycles of length $5$ and $7$ and on the cycle of length $5$ with one more
edge, the formal statement is a theorem that the kernel of Lean has checked by evaluation,
without the compiler; in particular the formal conditions can be satisfied.

The list of cases was tested through $16$ vertices as well (\nolinkurl{graphs_check_16.txt}).
The $488$ pairs $(G,\rho)$ as they are defined in Lean are those of the Python program, with
the same numbering and the same directions of the edges. That list was compared with an
enumeration which does not use the proof of Lemma~\ref{lem:shapes}: a connected graph with one
more edge than vertices and minimum degree at least $2$ is a spanning tree with at most four
leaves together with two further edges, and the graphs with at most $16$ vertices and without
a cycle of length $4$ that are obtained in this way from all such trees ($221$ trees at
$n=16$) are, up to isomorphism, the $244$ graphs of the list, each once. For each of them all
rotation systems and all automorphisms were computed; the orbits are as
Lemma~\ref{lem:rotations} says, and $\rho_0$ and $\rho_1$ meet each of them.

The third is Lean and its execution stack: Lean's kernel, which has checked the proofs of
\nolinkurl{check_sound}, \nolinkurl{formula_sat}, \nolinkurl{formulaOf_noZero},
\nolinkurl{no_pattern_of_lrat} and \nolinkurl{no_pattern_of_steps} (using only the three
standard axioms \nolinkurl{propext}, \nolinkurl{Classical.choice} and \nolinkurl{Quot.sound},
with no \nolinkurl{sorry} or \nolinkurl{native_decide}), together with Lean's compiler, the C
toolchain, the runtime environment and the verification logs covering all $488$ cases.
Crucially, the streaming I/O, LRAT parser and clause-ID renumbering in
\nolinkurl{StreamCheck.lean} ($249$ lines) lie \emph{outside} the soundness TCB: its
\nolinkurl{Verdict.verified} constructor carries a kernel-typed proof of unsatisfiability that
can only be produced by a valid empty-clause step inside \nolinkurl{Stream.lean} (only the
brief case-lookup, state-initialisation and verdict-printing wrapper in
\nolinkurl{StreamCheck.lean} connects a log entry to the intended graph $G$; detailed in
the forensic TCB audit \nolinkurl{paper/reviews/track-3c-stream-tcb-audit.md}). Keeping both
\textup{(E)} and the LRAT check inside Lean avoids cross-system translation at the cost of
trusting Lean's compiler, whereas tools such as \texttt{cake\_lpr} \cite{TanHeuleMyreen23}
verify LRAT checking down to machine code via CakeML and can independently re-check the
archived $n\le15$ formulas and DRAT (\texttt{.drup}) certificates after \texttt{drat-trim}
rewriting to LRAT.

\emph{Verification tiers ($n\le15$ vs.\ $n=16$).} We record transparently three ways in which
the $n=16$ streaming run offers a lighter audit trail than the $n\le15$ run:
\begin{itemize}
\item \emph{Proofs not archived:} The $104$ proofs at $n=16$ total $524$~GiB and were not
  retained on disk; only their SHA-256 digests are recorded, so re-checking a case requires
  re-running the solver (reproducibility of proof digests was checked on eight short cases in
  \nolinkurl{second_run_16.txt}).
\item \emph{Single-pass check:} Each $n=16$ proof was checked once by \texttt{streamcheck}
  (rather than additionally by \texttt{drat-trim} and \nolinkurl{lratcheck} as for $n\le15$).
\item \emph{Streaming module in the TCB:} Soundness at $n=16$ additionally relies on the
  $121$-line \nolinkurl{Stream.lean} wrapper around Lean's standard-library LRAT step
  functions.
\end{itemize}
Two contextual remarks clarify the scope of these differences. First, the $384$ archived
dual-checked certificates for $n\le15$ do not share this lighter audit trail (and can be shown
to yield $m\le\lfloor(19n-20)/15\rfloor$; Remark~\ref{rem:n15}). Second,
Lemma~\ref{lem:parity-all} (\cite{LPS97}) independently settles $12$ of the $52$ graphs at
$n=16$ (the odd--odd dumbbells, accounting for $24$ of the $50$ parity-excluded cases); each of
the remaining $40$ graphs ($5$ figure-eights, $14$ dumbbells, $21$ theta graphs) still relies
on one single-pass streamed proof for its surviving rotation class, though any independent
second-solver re-check need only cover those $40$ distinct cases (which accounted for $138.2$
core-hours and $191$~GiB of proof in the recorded run).

\emph{The first program and its tests.} Before \textup{(E)} was proved, the computation
depended on the Python program that writes the formulas (about $520$ lines), and we tested
that program in the six ways below (carried out on small graphs and on the $296$ cases with
at most $14$ vertices). These tests are no longer needed for Theorem~\ref{thm:P16}. Since the
Python and Lean programs write the same $488$ formulas, they remain as tests of the formal
statement: by \textup{(E)}, a pattern that satisfies the formal statement gives a solution of
the formula, and the tests compare the solutions of the formulas with the conditions as
printed here and with thrackles. A mistake that makes a formula too weak could not produce a
wrong theorem; a mistake that makes it too strong could.

\begin{enumerate}
\item \emph{Graphs that have thrackles.} For $27$ connected thrackleable graphs (the cycles
  of length $5$ to $8$, cycles with pendant paths, trees, and graphs with up to three
  vertices of degree $3$ or $4$) and all their rotation systems we counted the
  \emph{patterns of the formulas}: the assignments of the sign and order unknowns that can be
  extended to a solution. We compared with the number of thrackles, counted with labelled
  vertices up to orientation-preserving homeomorphisms of the sphere, so that a thrackle and
  its mirror image are counted separately; they were counted by a separate program, which
  builds drawings edge by edge and uses none of the conditions. Different thrackles in this
  sense have different crossing patterns. So by Proposition~\ref{prop:necessity} the first
  number must be at least the second, unless the formulas of these graphs are too strong.
  This holds for all $27$ graphs. The two numbers are equal for $26$ of them (for the cycles
  they are $2$, $16$, $184$ and $5088$), and for one tree with six vertices there are $72$
  patterns and $48$ thrackles.
\item \emph{Random thrackles of large graphs.} The same program produced $3170$ random
  thrackles, ten for each of $317$ graphs obtained from the $67$ graphs with $13$ and $14$
  vertices of Lemma~\ref{lem:shapes} by deleting one edge; for each graph several choices of
  the edge were made, next to a vertex of degree $3$ or $4$ and in the middle of a path. The
  crossing pattern of each of them extends to a solution of the formula of its graph. The
  formulas do see the orientation: when all signs are reversed and the rotation system is
  kept, the pattern is rejected for $3080$ of these thrackles; the other $90$ are thrackles
  of cycles, for which the changed pattern is that of the mirror image.
\item \emph{A second program.} A second program for the formulas was written by a separate
  run of the AI system that wrote the first one, from a written description of the conditions
  and without access to the first program. The description was made before we found that
  \textup{(T)} and \textup{(K)} suffice, and it contains more conditions: triangles of a
  second kind, and further conditions on the colours. Three one-line changes reduce the
  second program to \textup{(T)} and \textup{(K)}. In its original form it gives the
  expected number of patterns for each of eleven test graphs; in its reduced form it gives
  the same number as the first program for every rotation system of these graphs. It treats
  every rotation system up to reversal and makes no use of automorphisms. In its reduced form
  it gives $64$ formulas for the graphs with $13$ vertices and $78$ for those with $14$; they
  are unsatisfiable as well, with certificates checked in the same two ways. The two programs
  have the description in common, so this tests the translation into clauses and not the
  description; and two programs that were too strong in the same way would agree as well.
\item \emph{The conditions as printed here.} A direct implementation of \textup{(T)} and
  \textup{(K)} as stated in Section~\ref{sec:conditions}, without a solver and with no code
  in common with the program, was compared with the formulas on eight small graphs: five
  that have thrackles, and the smallest figure-eight, dumbbell and theta graph of
  Lemma~\ref{lem:shapes}. For six of them, the figure-eight among them, every abstract
  pattern was examined (up to $2.4\cdot10^7$ patterns for one graph and rotation system),
  and the patterns that the implementation accepts are exactly the patterns of the formula.
  For the dumbbell and the theta graph all $1\,492\,992$ systems of orders were examined for
  each rotation system; none of them satisfies \textup{(T)}, and the formulas have no
  solution. So for these three graphs the conclusion of Proposition~\ref{prop:unsat} holds
  without a solver and without Lean; it then rests on the direct implementation. In addition,
  for $23$ pairs of a graph with at most $11$ vertices and a rotation system, patterns of the
  formula were changed in one to three random places, $3000$ times each. The implementation
  and the formula, with the changed pattern fixed, gave the same verdict in all $69\,000$
  cases, of which $770$ were acceptances.
\item \emph{Statement by statement, on the graphs up to $14$ vertices.} For a given abstract
  pattern, every statement of a formula can be compared separately with the direct
  implementation of test~4: for an instance of \textup{(K1)} or \textup{(K2)} the truth value
  of its statement, and for a triangle whether its group of statements has a solution in the
  colours. We did this for six random abstract patterns on each of the $296$ pairs
  $(G,\rho)$ with at most $14$ vertices: $1.8$ million instances of \textup{(K)} and
  $232\,000$ triangles. A random pattern violates almost every triangle. So we did the same
  for the patterns of $634$ thrackles of the graphs of test~2 and for $3170$ patterns
  obtained from them by one to three random changes: $3.6$ million instances of \textup{(K)}
  and $521\,000$ triangles, of which $457\,000$ are satisfied. There was no disagreement. The
  test detects each of ten different mistakes that were put into the program on purpose, one
  at a time.
\item \emph{Every statement, on all patterns.} A statement of \textup{(K1)} or \textup{(K2)}
  contains only unknowns of the at most five edges that it names. So it can be compared with
  the direct implementation on \emph{all} abstract patterns of the small graph that these
  edges form, with the rotations of the large graph restricted to it. Likewise an equation of
  a triangle can be compared, on all systems of orders of its at most five edges, with the
  equation as it is printed. The $296$ formulas with at most $14$ vertices consist of $4.8$
  million statements; after renaming there are $942$ different statements of \textup{(K)} on
  $509$ small graphs and $2468$ different equations of \textup{(T)} on $776$ small graphs,
  and they were compared on $126$ million patterns in all. Every statement is equal to its
  instance in the direct implementation, and every clause of the $296$ formulas is either a
  defining clause of a sub-expression or the clause of a statement. This is what \textup{(E)}
  says, with the direct implementation in place of the formal statement.
\end{enumerate}

The logs of the computation call condition \textup{(T)} ``triangle families ip'', its
working name in the program at the time; condition \textup{(K)} was always part of the
formula and is not named there. Scripts in the repository write all $488$ formulas again
with the Python program and with the Lean program; they are identical, byte for byte, to the
formulas that were solved.

\begin{remark}\label{rem:K}
Condition \textup{(T)} alone does not suffice. For the smallest of the $244$ graphs, two
cycles of length $3$ with a common vertex, every system of orders satisfies \textup{(T)},
which does not involve the signs. For the $13$ graphs with $6$, $7$ and $8$ vertices the
solver reports that \textup{(T)} alone has no solution; these answers were not certified. The
formulas without \textup{(K)} are much harder: for the graphs with $8$ vertices the solver
needed $357$ seconds, whereas solving and checking the formulas with \textup{(K)} took $12$
seconds (Table~\ref{tab:cases}), and we did not go further.
\end{remark}

\section{From Theorem~\ref{thm:P16} to Theorem~\ref{thm:bound}}\label{sec:bound}

This section contains no computation. We follow the setup of Simon \cite{Simon26}, who
carried out the corresponding argument with $12$ in place of $16$. The reduction in
Lemma~\ref{lem:reduction} follows \cite[Section~4]{Simon26}, and the embedding and short-face
statements of Lemmas~\ref{lem:faces} and~\ref{lem:short}(a) follow
\cite[Theorem~2, Lemma~5 and the proof of Lemma~4]{Simon26}, the last one for faces of length
at most $12$. The discharging of Proposition~\ref{prop:count16} and the analytical sharpness
proof of Proposition~\ref{prop:sharp} are new. From Theorem~\ref{thm:P16} we use only the
following consequence.
\begin{itemize}
\item[\textup{(H)}] Every connected subgraph with at most $16$ vertices of a thrackleable
  graph contains at most one cycle.
\end{itemize}
Indeed, such a subgraph is thrackleable, so by Theorem~\ref{thm:P16} it has at most as many
edges as vertices.

\begin{lemma}\label{lem:reduction}
Let $b>0$ and let $\mathcal G$ be a family of thrackleable graphs closed under taking
subgraphs (such as all thrackleable graphs, or all bipartite thrackleable graphs). Suppose that
$m\le\frac{5n-b}{4}$ holds for every connected graph in $\mathcal G$ of minimum degree at
least $2$ that is not a cycle. Then every graph in $\mathcal G$ with $n\ge b$ vertices
satisfies $m\le\lfloor\frac{5n-b}{4}\rfloor$.
\end{lemma}

\begin{proof}
A connected graph that is a tree or contains exactly one cycle has $m\le n$. From any other
connected graph $G\in\mathcal G$, repeatedly deleting vertices of degree $1$ yields a connected
graph $G'\in\mathcal G$ of minimum degree at least $2$ that is not a cycle, with $n'\le n$
vertices and $m'=m-(n-n')$ edges. By hypothesis $m'\le\frac{5n'-b}{4}$, so
\[
  m\;=\;m'+(n-n')\;\le\;\frac{5n'-b}{4}+(n-n')
  \;=\;\frac{5n-b-(n-n')}{4}\;\le\;\frac{5n-b}{4}.
\]
Hence every connected graph in $\mathcal G$ satisfies $m\le\max\bigl(n,\frac{5n-b}{4}\bigr)$.

Now let $G\in\mathcal G$ have components $G_1,\dots,G_k\in\mathcal G$, where $G_i$ has
$n_i\ge1$ vertices and $m_i$ edges. If $m_i\le n_i$ for all $i$, then $m\le n$. Otherwise
$m_j>n_j$ for some $j$, hence $m_j\le\frac{5n_j-b}{4}$, while for every $i\ne j$ we have
$m_i\le\max\bigl(n_i,\frac{5n_i-b}{4}\bigr)\le\frac{5}{4}n_i$ (as $b>0$ and $n_i\ge1$);
summing over $i$ yields $m\le\frac{5n-b}{4}$. Thus
$m\le\max\bigl(n,\frac{5n-b}{4}\bigr)$ in all cases. Since $n\le\frac{5n-b}{4}$ if and
only if $n\ge b$, we obtain $m\le\frac{5n-b}{4}$ for all $n\ge b$, and as $m$ is an
integer, $m\le\lfloor\frac{5n-b}{4}\rfloor$.
\end{proof}

For the rest of this section $G$ is a connected thrackleable graph of minimum degree at least
$2$ that is not a cycle. Let $\Sigma$ be the sphere if $G$ is bipartite and the projective
plane otherwise, and let $\chi$ be the Euler characteristic of $\Sigma$: $\chi=2$ in the
first case and $\chi=1$ in the second. For cellular embeddings of graphs in these surfaces,
their faces and boundary walks, and Euler's formula we refer to
\cite[Sections~3.1--3.3]{MT01}. The \emph{length} of a face of a cellular embedding is the
length of its boundary walk, in which an edge that has the face on both sides occurs twice.

\begin{lemma}\label{lem:faces}
$G$ has a cellular embedding in $\Sigma$ in which every face has even length at least $6$. If
$f$ is the number of faces, then $n-m+f=\chi$, and the lengths of the faces add up to $2m$.
\end{lemma}

\begin{proof}
A bipartite thrackleable graph is planar \cite[Theorem~1.2]{LPS97}, and a connected
non-bipartite thrackleable graph has an embedding in the projective plane in which a cycle is
one-sided if and only if it is odd \cite[Theorem~2]{CN09} (see also \cite[Corollary~1]{FP19}).
On the sphere the embedding is cellular because $G$ is connected. On the projective plane $G$
contains an odd cycle; it is one-sided, its complement is an open disc, and the rest of the
connected graph $G$ cuts this disc into discs. So $n-m+f=\chi$ by Euler's formula. The
boundary walk of a face is contractible and therefore two-sided. So its length is even: on
the sphere because $G$ is bipartite, and on the projective plane because the parity of the
length and the one-sidedness of a closed walk depend only on the set of edges that it uses an
odd number of times, both define homomorphisms from the cycle space of $G$ to $\FF$, and these
agree on cycles. A boundary walk never turns back along an edge, because there is no vertex of
degree $1$. So length $2$ is impossible in a simple graph, and length $4$ would give a cycle
of length $4$, which is not thrackleable \cite[Lemma~2.1(i)]{LPS97}.
\end{proof}

We fix such an embedding. A \emph{side} of a face $F$ is an occurrence of an edge in the
boundary walk of $F$; it is \emph{shared} with the face on the other side of that edge, which
may be $F$ itself. So the length of $F$ is the number of its sides. Faces of length $6$, $8$,
$10$, $12$, $14$, $16$ are called hexagons, octagons, decagons, $12$-gons, $14$-gons and
$16$-gons.

\begin{lemma}\label{lem:short}
Assume \textup{(H)}.
\begin{itemize}
\item[\textup{(a)}] The boundary walk of a face of length at most $16$ is a cycle, each of
  its edges has the face on exactly one side, and different faces of length at most $16$ have
  different boundary cycles.
\item[\textup{(b)}] Two different cycles with $s\ge1$ common vertices have lengths that add up
  to at least $17+s$. If two disjoint cycles are joined by a walk with $\ell$ edges, their
  lengths add up to at least $18-\ell$.
\item[\textup{(c)}] A hexagon has no vertex in common with another hexagon, an octagon or a
  decagon; every walk from a hexagon to another hexagon has at least six edges, and every walk
  from a hexagon to an octagon has at least four edges. A hexagon shares no side with a
  $12$-gon, at most two sides with a $14$-gon and at most four sides with a $16$-gon. Two
  octagons have no common vertex, and every walk from an octagon to another octagon has at
  least two edges. An octagon shares no side with a decagon and at most two sides with a
  $12$-gon.
\end{itemize}
\end{lemma}

\begin{proof}
(a) Let $H$ be the subgraph formed by the vertices and edges of the boundary walk $W$. It is
connected, it has at most $16$ vertices, and its minimum degree is at least $2$ because $W$
never turns back. By \textup{(H)} it contains at most one cycle, so $H$ is a cycle $C$, and
$W$ runs $k$ times around $C$. A boundary walk uses an edge at most twice, so $k\le2$. Call a
local angular sector at a vertex $v$ between two consecutive incident edges (in a local cyclic
order around $v$, which exists on $\Sigma$ up to reversal) a \emph{corner} at $v$; thus $v$
has $\deg(v)$ corners (in particular, two when $\deg(v)=2$), each lying in one face, and the
boundary walks of all faces together pass every corner exactly once. If $k=2$, then $W$ passes
every vertex $v$ of $C$ twice, each time traversing a corner between the two edges of $C$ at
$v$, so both corners at $v$ lie between those two edges and hence $\deg(v)=2$. Then no further
edge meets $C$, so $G=C$, which is excluded. If two faces had the same boundary cycle $C$, the
same argument would give $G=C$.

(b) In both cases the union of the two cycles, respectively of the two cycles and the walk,
is a connected subgraph that contains two cycles. By \textup{(H)} it has at least $17$
vertices, and it has at most $|C|+|C'|-s$, respectively $|C|+|C'|+\ell-1$, vertices.

(c) By (b): two hexagons ($6+6<18$), a hexagon and an octagon ($6+8<18$), a hexagon and a
decagon ($6+10<18$), and two octagons ($8+8<18$) have no common vertex; a walk between two
hexagons has $\ell\ge18-12=6$ edges, a walk between a hexagon and an octagon has
$\ell\ge18-14=4$ edges, and a walk between two octagons has $\ell\ge18-16=2$ edges. A hexagon
and a $12$-gon have at most $1$ common vertex, a hexagon and a $14$-gon at most $3$, a
hexagon and a $16$-gon at most $5$, an octagon and a decagon at most $1$, and an octagon and a
$12$-gon at most $3$. By (a), two faces of length at most $16$ that share $k\ge1$ sides have
different boundary cycles whose common edges form a proper subgraph of a cycle and therefore
have at least $k+1$ common vertices. All statements of (c) follow.
\end{proof}

\begin{proposition}\label{prop:count16}
Assume \textup{(H)}. Then $2m\ge10f$, and hence
\[
  m\;\le\;\frac{5}{4}(n-\chi).
\]
\end{proposition}

\begin{figure}[tp]
\centering
\includegraphics[width=0.92\textwidth]{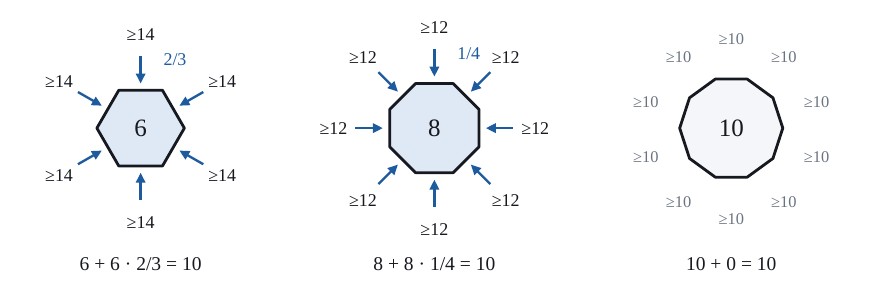}
\caption{The charge transfers in Proposition~\ref{prop:count16}. A hexagon receives
$\frac{2}{3}$ across each side from faces of length at least $14$; an octagon receives
$\frac{1}{4}$ across each side from faces of length at least $12$; a decagon shares no side
with a hexagon or an octagon and neither gives nor receives.}
\label{fig:charges}
\end{figure}

\begin{proof}
Give every face its length as charge; the total charge is $2m$. Let every face of length at
least $14$ pass $\frac{2}{3}$ across each of its sides shared with a hexagon, and let every
face of length at least $12$ pass $\frac{1}{4}$ across each of its sides shared with an
octagon (Figure~\ref{fig:charges}). We show that afterwards every face has charge at least
$10$. Then $2m\ge10f=10(m-n+\chi)$ by Lemma~\ref{lem:faces}, which rearranges to
$8m\le10(n-\chi)$, that is, $m\le\frac{5}{4}(n-\chi)$.

\emph{Hexagons.} By Lemma~\ref{lem:short}(a) the face on the other side of each side of a
hexagon is a different face, and by Lemma~\ref{lem:short}(c) it is not a hexagon, an octagon,
a decagon or a $12$-gon; so it has length at least $14$. A hexagon ends with
$6+6\cdot\frac{2}{3}=10$.

\emph{Octagons.} By Lemma~\ref{lem:short}(a) and~(c) the face across every side of an octagon
is a different face of length at least $12$. An octagon ends with
$8+8\cdot\frac{1}{4}=10$.

\emph{Decagons.} By Lemma~\ref{lem:short}(c) a decagon shares no side with a hexagon or an
octagon, so it neither gives nor receives and ends with charge $10$.

In the remaining cases let $F$ be a face of length $d\ge12$, with $h$ sides shared with
hexagons and $o$ sides shared with octagons. By Lemma~\ref{lem:short}(a), each side of $F$ is
shared with at most one other face, so $F$ gives away $\frac{2}{3}h+\frac{1}{4}o$. Whenever
two sides of $F$ are shared with two different faces $X$ and $Y$, each a hexagon or an
octagon, the sides strictly between them along $\partial F$ (in either direction) form a walk
from $X$ to $Y$; by Lemma~\ref{lem:short}(c) there are at least $6$ such sides if both $X,Y$
are hexagons, at least $4$ if one is a hexagon and the other an octagon, and at least $2$ if
both are octagons.

\emph{Case $d=12$.} By Lemma~\ref{lem:short}(c), $h=0$. If at most one octagon shares sides
with $F$, then $o\le2$. If $k\ge2$ distinct octagons share sides with $F$, then each shares at
most $2$ sides ($o\le2k$), and going round the $12$-cycle of $F$ the octagon changes at least
$k$ times, each time across at least $2$ sides shared with no octagon ($o\le12-2k$). Thus
$o\le\min(2k,12-2k)\le6$ in all cases, so $F$ gives away at most $\frac{6}{4}=\frac{3}{2}<2$
and keeps at least $10$.

\emph{Case $d=14$.} If at most one hexagon shares sides with $F$, then $h\le2$ by
Lemma~\ref{lem:short}(c); if at least two different hexagons share sides with $F$, then going
round $\partial F$ the hexagon changes at least twice across at least $6$ non-hexagon sides
each time, giving $h\le14-12=2$ as well. If $h=0$, then $F$ gives away at most
$\frac{14}{4}<4$. If $h\ge1$ and $o=0$, then $F$ gives away at most $\frac{4}{3}<4$. If
$h\ge1$ and $o\ge1$, then going round $\partial F$ there are at least two minimal transitions
between a hexagon side and an octagon side, each crossing at least $4$ sides shared with
neither a hexagon nor an octagon; hence $h+o\le14-8=6$, and $F$ gives away at most
$\frac{2}{3}h+\frac{1}{4}(6-h)=\frac{3}{2}+\frac{5}{12}h\le\frac{7}{3}<4$. In every subcase
$F$ keeps more than $10$.

\emph{Case $d=16$.} A single hexagon shares at most $4$ sides with $F$, and at least two
different hexagons leave two disjoint gaps of at least $6$ non-hexagon sides each, giving
$h\le16-12=4$. Hence $F$ gives away at most
$\frac{2}{3}h+\frac{1}{4}(16-h)=4+\frac{5}{12}h\le\frac{17}{3}<6$ and keeps more than $10$.

\emph{Case $d\ge18$.} Since $o\le d-h$, $F$ gives away at most
$\frac{2}{3}h+\frac{1}{4}(d-h)=\frac{d}{4}+\frac{5}{12}h$. Thus $F$ keeps at least $10$
whenever $\frac{d}{4}+\frac{5}{12}h\le d-10$, which is equivalent to
\[
  5h\;\le\;9d-120.
\]
If at most one hexagon shares sides with $F$, then $h\le6$ (by Lemma~\ref{lem:short}(a), a
hexagon has six sides, each with a single other face across it), and $5h\le30<42\le9d-120$.
If at least two different hexagons share sides with $F$, then going round $\partial F$ the
hexagon changes at least twice across at least $6$ non-hexagon sides each time, so
$h\le d-12$, and $5h\le5d-60<9d-120$ since $4d\ge72>60$.
\end{proof}

\begin{figure}[tp]
\centering
\includegraphics[width=0.72\textwidth]{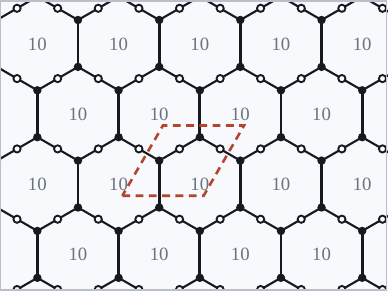}
\caption{The stretched decagonal honeycomb $\Gamma$ of Proposition~\ref{prop:sharp}: vertical
edges of the regular hexagonal lattice have length $1$ and both diagonal directions are
subdivided once into paths of length $2$. Each cell has $6$ degree-$3$ vertices (solid dots)
and $4$ degree-$2$ vertices (open dots), so every face is a $10$-cycle (decagon); a
fundamental period (dashed parallelogram) contains $1$ decagon, $4$ vertices ($2$ of
degree~$3$ and $2$ of degree~$2$) and $5$ edges ($m/n=\frac{5}{4}$), and every connected
subgraph with two cycles has at least $17$ vertices.}
\label{fig:pattern}
\end{figure}

\begin{proof}[Proof of Theorem~\ref{thm:bound}]
By Theorem~\ref{thm:P16}, \textup{(H)} holds. By Proposition~\ref{prop:count16}, every
connected thrackleable graph of minimum degree at least $2$ that is not a cycle satisfies
$m\le\frac{5(n-\chi)}{4}$, hence $m\le\frac{5n-5}{4}$ in general ($\chi\ge1$) and
$m\le\frac{5n-10}{4}$ when the graph is bipartite ($\chi=2$). Applying
Lemma~\ref{lem:reduction} with $b=5$ (for all thrackleable graphs, $n\ge5$) and $b=10$ (for
bipartite thrackleable graphs, $n\ge10$) gives Theorem~\ref{thm:bound}.
\end{proof}

\begin{proposition}\label{prop:sharp}
There exists a sequence of finite connected bipartite plane graphs $G_k$ of minimum degree at
least $2$ and even face lengths at least $10$ that satisfy \textup{(H)} and have
$m(G_k)/n(G_k)\to\frac{5}{4}$ as $k\to\infty$. Consequently, no argument using only
\textup{(H)} and the conclusions of Lemma~\ref{lem:faces} can improve the asymptotic constant
below $\frac{5}{4}$.
\end{proposition}

\begin{proof}
Consider the stretched hexagonal lattice $\Gamma$ of Figure~\ref{fig:pattern}, obtained from
the regular hexagonal tiling of the plane by keeping all edges of one parallel direction
(which form a perfect matching $M$ of the hexagonal tiling) as single edges of length $1$ and
subdividing every edge of the other two parallel directions once into a path of length $2$.
Every face of $\Gamma$ has two edges of length $1$ and four subdivided edges of length $2$, so
every face is a decagon (length $10$). Because every face has even length, every cycle of
$\Gamma$ has even length, so $\Gamma$ is bipartite with maximum degree $3$. A fundamental
period contains $1$ decagon, $4$ vertices ($2$ of degree $3$ and $2$ of degree $2$) and $5$
edges, giving $m/n=\frac{5}{4}$.

We show that $\Gamma$ satisfies \textup{(H)}. First, every cycle $C$ of $\Gamma$ of length at
most $14$ is a decagonal face boundary (and every other cycle has length at least $16$).
Indeed, suppose $C$ encloses $k\ge1$ hexagonal-tiling faces, and let $T$ be the induced dual
subgraph on those $k$ faces in the triangular lattice, with $e_{\mathrm{int}}$ edges; then $C$
traverses $\ell_{\mathrm{hex}}=6k-2e_{\mathrm{int}}$ honeycomb edges, of which say $c_1$ lie
in $M$. Because $M$ is a matching, no two consecutive honeycomb edges on $C$ belong to $M$, so
$c_1\le\ell_{\mathrm{hex}}/2$ and therefore
$|C|=c_1+2(\ell_{\mathrm{hex}}-c_1)=2\ell_{\mathrm{hex}}-c_1\ge\frac{3}{2}\ell_{\mathrm{hex}}$.
We check $k$:
\begin{itemize}
\item For $k=1$, $C$ is a face boundary and $|C|=10$.
\item For $k=2$, two adjacent faces share one honeycomb edge of length $w\in\{1,2\}$, so
  $|C|=20-2w\in\{16,18\}$.
\item For $k=3$, either $e_{\mathrm{int}}=3$ (three mutually adjacent faces meeting at a
  degree-$3$ vertex, sharing one edge of each direction of total length $1+2+2=5$, so
  $|C|=30-10=20$) or $e_{\mathrm{int}}=2$ (total shared length at most $4$, so
  $|C|\ge30-8=22$).
\item For $k\ge4$, every bounded face of $T$ has length at least $3$ and the outer boundary
  walk of $T$ has length at least $4$ (no unit lattice triangle encloses an interior lattice
  point), so Euler's formula gives $e_{\mathrm{int}}\le 3k-7$, hence
  $\ell_{\mathrm{hex}}=6k-2e_{\mathrm{int}}\ge14$, $|C|\ge\frac{3}{2}\cdot14=21$, and
  $|C|\ge22$ since $|C|$ is even.
\end{itemize}
Thus every cycle of length at most $14$ has length $10$ and bounds a face.

Now every minimal connected subgraph $H\subseteq\Gamma$ with two cycles is a figure-eight
(impossible, as $\Delta(\Gamma)=3$), a dumbbell (which has at least $10+10+1-1=20$ vertices,
since every cycle has length at least $10$), or a theta graph. If a theta graph
$H\subseteq\Gamma$ had at most $16$ vertices, its three cycles of even lengths
$c_1\le c_2\le c_3$ would satisfy $c_1+c_2+c_3=2(|V(H)|+1)\le34$, forcing
$c_3\le34-10-10=14$; hence all three cycles would be decagonal face boundaries. Yet two
distinct decagonal faces share at most one honeycomb edge (of length $w\in\{1,2\}$), so their
symmetric difference has length $20-2w\ge16>14$, a contradiction. Thus $\Gamma$ satisfies
\textup{(H)} (and two faces sharing a length-$2$ edge realise a theta graph on $17$ vertices).

Finally, let $G_k$ be the union of the boundary cycles of all faces of $\Gamma$ within dual
distance $k$ of a fixed face. Then $G_k$ is a finite connected bipartite plane graph of
minimum degree at least $2$ and girth $10$---so every face of $G_k$, including its outer face,
has even length at least $10$---satisfying \textup{(H)} as a subgraph of $\Gamma$. Counting the
central face and $6j$ cells in each dual ring $1\le j\le k$ gives $A_k=1+3k(k+1)$ bounded
decagonal faces; before subdivision the outer boundary has $6(2k+1)$ honeycomb edges divided
equally among the three parallel directions, so after subdivision the outer face has length
$B_k=10(2k+1)$. Face-edge incidence ($2m=10A_k+B_k$) and Euler's formula ($n-m+A_k+1=2$) yield
$m(G_k)=5A_k+B_k/2$ and $n(G_k)=4A_k+B_k/2+1$, whence $m(G_k)/n(G_k)\to\frac{5}{4}$ as
$k\to\infty$.
\end{proof}

We do not claim that the graphs $G_k$ of Proposition~\ref{prop:sharp} are thrackleable.

\begin{remark}\label{rem:n15}
If one restricts solely to the $384$ archived, dual-checked certificates for $n\le15$ (leaving
out the streamed $n=16$ run), then face discharging combined with weighted counting of
degree-$2$ corners yields $m\le\lfloor(19n-20)/15\rfloor$ for $n\ge5$ (and
$\lfloor(19n-40)/15\rfloor$ for bipartite graphs with $n\ge10$), while a periodic plane graph
of octagons, decagons and $12$-gons gives a lower bound of $43/34\approx1.2647$ on that
framework. Passing from $n=15$ to $n=16$ both
improves the constant from $\frac{19}{15}\approx1.2667$ to $\frac{5}{4}=1.25$ and collapses
the sharpness interval to a single point, with a substantially shorter discharging proof.
\end{remark}

\section{Concluding remarks and open problems}\label{sec:open}

Write \textup{(H$_k$)} for the hypothesis that every connected subgraph with at most $k$
vertices of a thrackleable graph contains at most one cycle. Table~\ref{tab:progression}
summarises the asymptotic edge-density constants derivable from \textup{(H$_k$)} together with
the cellular-embedding properties of Lemma~\ref{lem:faces}.

\begin{table}[htp]
\centering
\caption{Best asymptotic constant $c$ in $m\le c\,n+O(1)$ obtainable from \textup{(H$_k$)} and
Lemma~\ref{lem:faces}.}
\label{tab:progression}
{\small\setlength{\tabcolsep}{4.8pt}\renewcommand{\arraystretch}{1.35}%
\begin{tabular}{@{}rcccl@{}}
\toprule
threshold $k$ & lower bound & upper bound & status & source\\
\midrule
$12$ & $\frac43\approx1.3333$ & $\frac43\approx1.3333$ & proved, sharp & \cite{Simon26} (see also \cite{Tomar26})\\
$15$ & $\frac{43}{34}\approx1.2647$ & $\frac{19}{15}\approx1.2667$ & recorded & Remark~\ref{rem:n15}\\
$16$ & $\frac54=1.2500$ & $\frac54=1.2500$ & proved, sharp & Thm.~\ref{thm:bound}, Prop.~\ref{prop:sharp}\\
\bottomrule
\end{tabular}}
\end{table}

Our results leave three natural directions open.
\begin{enumerate}
\item \emph{Independent re-verification at $n=16$ and formalising \textup{(K)}.} Because the
  $524$~GiB of raw LRAT proofs at $n=16$ were streamed and not archived, an independent second
  run---ideally with a different solver or independent streaming LRAT checker---would bring
  $n=16$ to the same multi-checker audit standard as $n\le15$. By Lemmas~\ref{lem:rotations}
  and~\ref{lem:parity-all}, such a check need only cover the $40$ distinct non-parity-excluded
  cases at $n=16$ ($5$ figure-eights, $14$ dumbbells, $21$ theta graphs). On the formalisation
  side, formalising Lemmas~\ref{lem:T} and~\ref{lem:K} directly from polygonal drawings into
  the \nolinkurl{Thrackle.Pattern} interface of \nolinkurl{lean/formula/}
  (Remark~\ref{rem:lean}) would remove the remaining unformalised topological links from
  Theorem~\ref{thm:P16}.
\item \emph{Combinatorial completeness of \textup{(T)} and \textup{(K)}.} Every minimal
  $C_4$-free graph with $m=n+1$ and $n\le16$ is refuted by \textup{(T)} and \textup{(K)} alone,
  without testing realisability, even though non-realisable abstract patterns already exist for
  thrackleable graphs (such as the $6$-vertex tree in Section~\ref{sec:trust}). Does every
  $C_4$-free figure-eight, dumbbell or theta graph fail to admit an abstract pattern satisfying
  \textup{(T)} and \textup{(K)}, or is there some $n\ge17$ at which a non-realisable pattern
  survives?
\item \emph{The $n\ge17$ structural frontier.} By standard Woodall and Conway doubling
  reductions \cite{Woodall71}, any counterexample to Conway's conjecture reduces to an
  even--even figure-eight $(C_{2p}\vee C_{2q},\rho_0)$ with $p,q\ge3$; Theorem~\ref{thm:P16}
  forces $2p+2q-1\ge17$, i.e.\ $p+q\ge9$, making $C_6\vee C_{12}$ and $C_8\vee C_{10}$ the
  smallest open cases. In this regime, any crossing-parity law modulo~$2$---for instance, the
  cycle rank-parity identity observed along the way, that for independent edges $a_i,a_j$ of a
  consistently oriented thrackled $n$-cycle at cyclic distance $d=j-i$, the sum of the
  crossing's ranks along $a_i$ and $a_j$ equals $(d-1)(n-d-1)+n\pmod 2$ (verified across all
  $16$ drawings of $C_6$ and all $5088$ drawings of $C_8$)---cannot by itself exclude an even--even figure-eight, because
  bipartite planar graphs admit generalised thrackles \cite{CN00}. Pushing beyond finite
  verification will therefore require a uniform invariant that genuinely couples the signed
  integer geometry of~\textup{(K2)} with simultaneous closure of both cycles.
\end{enumerate}

\section*{Code and data}

The standalone reproducibility package is available at \url{https://github.com/trivial-si/ctc}:
the Lean files ($\approx4310$ lines in \nolinkurl{lean/formula/} and
\nolinkurl{lean/lratcheck/}, using no library besides Lean's own) with the program that writes
the formulas, the statement of \textup{(T)} and \textup{(K)}, the proofs of \textup{(E)} and
\nolinkurl{formulaOf_noZero}, the whole-file checker (\nolinkurl{formula check}), the streaming
checker (\nolinkurl{Stream.lean} and \nolinkurl{StreamCheck.lean}) and \nolinkurl{speccheck}
(verifying all $488$ graph instances and testing the formal statement on thrackles); the
streaming TCB audit report (\nolinkurl{paper/reviews/track-3c-stream-tcb-audit.md}); the Python
formula writer ($\approx520$ lines) and the whole-file and streaming verification drivers
(\nolinkurl{verify.py}, \nolinkurl{verify_stream.py}, \nolinkurl{stream_summary.py}); scripts
that regenerate all $488$ formulas with either program and compare them against the recorded
SHA-256 digests; the full logs of the computation for $5\le n\le16$, with SHA-256 digests of
every formula and every proof (including \nolinkurl{data/n16/summary_16.txt},
\nolinkurl{second_run_16.txt} and \nolinkurl{wrong_proofs_16.txt}); the tests of
Section~\ref{sec:trust} with their recorded outputs; the enumeration check through $16$ vertices
(\nolinkurl{graphs_check_16.txt}); and independent checks of Lemma~\ref{lem:parity-all}
(\nolinkurl{tests/parity_check_16.py}) and Proposition~\ref{prop:sharp}
(\nolinkurl{tests/sharpness_check_16.py}). The archived DRAT (\texttt{.drup}) certificates for $5\le n\le15$ take $46$~GB
($14.2$~GB for $5\le n\le14$ and $31.8$~GB for $n=15$): \href{https://doi.org/10.5281/zenodo.24712139}{doi:10.5281/zenodo.24712139}; the
$524$~GiB of streamed proofs for $n=16$ were not stored on disk, only their SHA-256 digests.

\section*{Acknowledgements}

The author gratefully acknowledges the AI systems Astra (OpenAI), Fable (Anthropic) and Neon
(Google) for extensive assistance throughout this project, including problem exploration,
formula-encoder and streaming-checker engineering, Lean~4 proof development, discharging and
sharpness derivations, adversarial refereeing, literature cross-checking and manuscript
drafting. The author takes full responsibility for the mathematical statements, proofs, formal
specification and verification records presented in this paper.

\end{document}